\documentclass[11pt]{article}
\usepackage{graphicx} 

\usepackage{amsmath}
\usepackage{amssymb}
\usepackage{amsthm}
\usepackage{xcolor}
\usepackage{tikz}
\usepackage{mathrsfs}
\usepackage{enumitem}
\usepackage{mismath}
\usepackage{dsfont}

\usepackage{indentfirst}

\newcommand{\dd}{\mathrm{d}}
\newcommand{\ind}{\mathds{1}}
\numberwithin{equation}{section}

\theoremstyle{plain}
\newtheorem{theorem}{Theorem}[section]
\newtheorem{lemma}[theorem]{Lemma}
\newtheorem{proposition}[theorem]{Proposition}
\newtheorem{corollary}[theorem]{Corollary}

\theoremstyle{definition}
\newtheorem{definition}[theorem]{Definition}

\theoremstyle{remark}
\newtheorem{remark}[theorem]{Remark}

\title{Visual Gap Distributions on Veech Surfaces}
\author{
  Sirui Huang\\[4pt]
  {\small Qiuzhen College, Tsinghua University}\\[2pt]
  {\small\texttt{sr-huang24@mails.tsinghua.edu.cn}}
}
\date{}
\usepackage[a4paper,left=25mm,right=25mm,top=25mm,bottom=25mm]{geometry}
\usepackage{fancyhdr}

\DeclareMathOperator{\diag}{diag}

\DeclareMathOperator{\supp}{supp}
\DeclareMathOperator{\essinf}{ess\,inf}
\DeclareMathOperator{\leb}{Leb}
\DeclareMathOperator{\dist}{dist}

\begin{document}
\maketitle

\begin{abstract}
We study normalized gaps between consecutive directions
of visible holonomy vectors on Veech surfaces.
For every star-shaped region, we establish the existence
of the associated visual gap distribution.
We call the distribution associated with the unit disk
centered at the origin the canonical distribution.
Our explicit integral formula expresses the visual gap distribution
for any star-shaped region as a weighted average of
rescaled canonical distributions.
We also show that the support of the visual gap distribution is a half-line with a positive left endpoint. For each fixed Veech surface, the left endpoint of this support, which depends on the region, is maximal precisely for disks centered at the origin. In addition, we show that both the slope gap distribution associated with the triangle
$\{(x,y):0\le y\le x\le1\}$ and the visual gap
distribution associated with the circular sector
$\{(x,y):0\le y\le x,\ x^2+y^2\le1\}$ equal
the canonical distribution.
Finally, we prove that the visual gap distribution is invariant under the
$\mathrm{SL}(2,\mathbb R)$-action on the Veech surface
with the region fixed.
\end{abstract}


\section{Introduction}\label{sec:introduction}
We study normalized gaps between consecutive directions of visible holonomy vectors on Veech surfaces.
In particular, we are interested in how the
gap distribution depends on the region used to truncate
the set of visible holonomy vectors.

Let $L>0$ and $0\le \xi_1(Q)<\cdots<\xi_{N(Q)}(Q)\le L$, with $N(Q)\ge2$ for all sufficiently large $Q$.
Define the normalized gap by $\eta_i(Q)=(N(Q)-1)(\xi_{i+1}(Q)-\xi_i(Q))/L$ for $1\le i\le N(Q)-1$.
The \emph{empirical probability measure} of the normalized gaps is
\begin{equation}\label{eq:local-gap-empirical}
    \mu_Q = \frac{1}{N(Q)-1}\sum_{i=1}^{N(Q)-1}\delta_{\eta_i(Q)}.
\end{equation}
Here $\delta_z$ is the Dirac probability measure at $z$.
If $\mu_Q$ converges weakly to a probability measure $\mu$ on $[0,\infty)$ as $Q \to \infty$, we call $\mu$ the \emph{gap distribution}.
We can also consider the circle case $[0,L]/\sim$,
where we identify the endpoints and use cyclic gaps.
That is, we require $0\le \xi_1(Q)<\cdots<\xi_{N(Q)}(Q)<L$, set $\xi_{N(Q)+1}(Q)=\xi_1(Q)+L$, and define the normalized gap by $\eta_i(Q)=N(Q)(\xi_{i+1}(Q)-\xi_i(Q))/L$ for $1\le i\le N(Q)$.
In this case, the empirical probability measure is
\begin{equation}\label{eq:cyclic-gap-empirical}
    \mu_Q = \frac{1}{N(Q)}\sum_{i=1}^{N(Q)}\delta_{\eta_i(Q)}.
\end{equation}
As in the interval case, if $\mu_Q$ converges weakly to a probability measure $\mu$ on $[0,\infty)$ as $Q\to\infty$, we call $\mu$ the gap distribution.

Let $\Lambda$ be a closed and discrete subset of
$\mathbb{R}^2$ with $0\notin\Lambda$.
We obtain its visible subset $\widehat{\Lambda}$ by
retaining the point closest to the origin in each
direction represented in $\Lambda$.
Let $\mathcal{D}$ be a bounded region in $\mathbb{R}^2$.
For $Q>0$, we consider the arguments of the points in
$\widehat{\Lambda}\cap Q\mathcal{D}$.
Taking $L=2\pi$ in the circle case, we obtain the
corresponding empirical probability measures.
If these measures converge weakly to a probability
measure as $Q\to\infty$, we call the limit the
\emph{visual gap distribution}.

In \cite{boca2000distribution}, Boca, Cobeli, and Zaharescu 
studied the visual gap distribution of primitive
lattice points in $\mathbb{Z}^2$.
For any bounded region $\mathcal{D}$ star-shaped with respect to the origin
and having piecewise $C^1$ boundary, they proved the
existence of the visual gap distribution and gave
an explicit integral formula in terms of the radial
function of the region.
Note that the primitive lattice points in $\mathbb{Z}^2$ are
precisely the visible holonomy vectors of the marked
square torus.
Motivated by their work, we extend this result to
the visible holonomy vectors of arbitrary Veech surfaces
(see Section~\ref{sec:slope gap section} for definitions
and conventions).

Throughout this paper, we call a set
$\mathcal{D}\subseteq\mathbb{R}^2$
a \emph{star-shaped region} if
\[
\mathcal{D}
=\{r(\cos\phi,\sin\phi):0\le\phi\le2\pi,\ 0\le r\le r_{\mathcal{D}}(\phi)\},
\]
where the radial function $r_{\mathcal{D}}:[0,2\pi]\to(0,\infty)$ is continuous with $r_{\mathcal{D}}(0)=r_{\mathcal{D}}(2\pi)$. 
Here we do not require the radial function
to be piecewise $C^1$.
Let
\[
    \rho_\mathcal{D}(\phi)=\frac{\pi r_\mathcal{D}(\phi)^2}{\mathrm{Area}(\mathcal{D})}
\]
for every $\phi\in[0,2\pi]$. Then we have
\[
    \frac{1}{2\pi}\int_0^{2\pi}\rho_\mathcal{D}(\phi)\,\dd\phi=1.
\]
We can see that if a point is chosen uniformly at random from
$\mathcal{D}$, its argument has probability density
$\rho_{\mathcal{D}}(\phi)/(2\pi)$ on $[0,2\pi)$.

For a Veech surface $(X,\omega)$, let
$\widehat{\Lambda}_\omega$ be its set of visible
holonomy vectors (see Section~\ref{sec:slope gap section}).
We denote the visual gap distribution of
$\widehat{\Lambda}_\omega$ associated with $\mathcal D$ by
$\mu^v_{\widehat{\Lambda}_\omega,\mathcal D}$
whenever it exists.
Our main theorem establishes its existence and gives
an explicit integral formula.

\begin{theorem}\label{whole region visual gap}
For every Veech surface $(X,\omega)$ and every
star-shaped region $\mathcal{D}$, the visual gap
distribution $\mu^v_{\widehat{\Lambda}_\omega,\mathcal{D}}$
exists.
Moreover, let $B$ be the closed unit disk centered at the origin. For every $t\ge 0$, let
\[
    H_\omega(t)
    =\mu^v_{\widehat{\Lambda}_\omega,B}([t,\infty))
\]
be the tail function of the visual gap distribution
associated with $B$.
Then we have
\begin{equation}\label{eq:full-visual-law}
    \mu^v_{\widehat{\Lambda}_\omega,\mathcal{D}}([t,\infty))
    =\frac{1}{2\pi}\int_0^{2\pi}
    \rho_{\mathcal{D}}(\phi)
    H_\omega(\rho_{\mathcal{D}}(\phi)t)
    \,\dd\phi
\end{equation}
for every $t\ge0$.
\end{theorem}

We call $\mu^v_{\widehat{\Lambda}_\omega,B}$ the \emph{canonical distribution} for the Veech surface $(X,\omega)$. The formula~\eqref{eq:full-visual-law} is a weighted average of rescaled canonical tail functions with the weight $\rho_\mathcal{D}(\phi)\dd\phi/(2\pi)$.
Both the weights and the rescalings are determined by the function $\rho_\mathcal{D}$. Thus, once $H_\omega$ is known, the visual gap distribution
associated with any star-shaped region $\mathcal D$ can be computed
directly from its radial function $r_{\mathcal D}$.

In view of \eqref{eq:full-visual-law}, we first study
the canonical distribution. Set $\tau_\omega=\inf\supp\mu^v_{\widehat{\Lambda}_\omega,B}$. The no-small-gaps property (see~\cite{athreya2012distribution}) implies  $\tau_\omega>0$.
Further details about $\tau_\omega$ can be found in Section~\ref{property section}. Our next result describes the density and support of the canonical distribution.

\begin{proposition}\label{sp:canonical}
For every Veech surface $(X,\omega)$, the canonical distribution admits a continuous density function which is identically zero on $[0,\tau_\omega]$ and is strictly positive on $(\tau_\omega,\infty)$.
In particular,
\begin{equation}\label{sp:canonical-support}
 \supp\mu^v_{\widehat{\Lambda}_\omega,B}=[\tau_\omega,\infty).
\end{equation}
\end{proposition}

To prove the strict positivity of the density above
$\tau_\omega$, we use the decomposition of the
Poincar\'e section associated with a Veech surface
into finitely many winning polygons, as established
by Kumanduri, Sanchez, and Wang~\cite{kumanduri2024slope}.

Combining Proposition~\ref{sp:canonical} with
\eqref{eq:full-visual-law}, we show that the support
of the visual gap distribution in every star-shaped
region is a half-line and determine its left endpoint. This extends the support result of Boca, Cobeli,
and Zaharescu~\cite[Theorem~0.2]{boca2000distribution}
for primitive lattice points.

\begin{theorem}\label{whole region endpoint}
    Let $(X,\omega)$ be a Veech surface, let $\mathcal{D}$ be a star-shaped region, and let $\tau_\omega$ be the left endpoint of the support of the canonical distribution.
    Let $R_{\mathcal{D}}=\underset{0\le\phi \le 2\pi}{\max}r_{\mathcal{D}}(\phi)$.
    Then we have
    \begin{equation}\label{sp:full-v}
        \supp\mu^v_{\widehat{\Lambda}_\omega,\mathcal{D}}
        =\left[\frac{\mathrm{Area}(\mathcal{D})\tau_\omega}{\pi R_{\mathcal{D}}^2},\infty\right).
    \end{equation}
    In particular, the left endpoint is at most $\tau_\omega$, with equality if and only if $\mathcal{D}$ is a disk centered at the origin.
\end{theorem}

\begin{figure}[htbp]
\centering
\begin{tikzpicture}[x=0.95cm,y=0.95cm,line width=0.7pt]
    \pgfmathdeclarefunction{starregionradius}{1}{%
        \pgfmathparse{1.9+0.45*cos(2*(#1-210))+0.15*cos(#1-210)}%
    }
    \coordinate (O) at (0,0);
    \coordinate (P) at (55:{starregionradius(55)});
    \coordinate (M) at (210:2.5);
    \filldraw[fill=black!8,draw=black]
        plot[domain=0:360,samples=361,variable=\t]
        ({starregionradius(\t)*cos(\t)},{starregionradius(\t)*sin(\t)})
        -- cycle;
    \draw[dashed] (O) circle[radius=2.5];
    \draw[->,thin] (O) -- (2.95,0) node[right] {$x$};
    \draw (O) -- (P)
        node[pos=0.64,above,sloped] {$r_{\mathcal D}(\phi)$};
    \draw (O) -- (M)
        node[midway,below,sloped] {$R_{\mathcal D}$};
    \draw (0.48,0) arc[start angle=0,end angle=55,radius=0.48];
    \node at (27.5:0.76) {$\phi$};
    \node at (-0.85,0.65) {$\mathcal D$};
    \fill (O) circle[radius=1.3pt] node[below right] {$0$};
    \fill (P) circle[radius=1.3pt];
    \fill (M) circle[radius=1.3pt];
\end{tikzpicture}
\caption{A star-shaped region $\mathcal D$, with
$R_{\mathcal D}=\max_{\phi\in[0,2\pi]}r_{\mathcal D}(\phi)$.
The dashed circle bounds the smallest disk centered at the origin containing $\mathcal D$.}
\label{fig:star-shaped-region}
\end{figure}
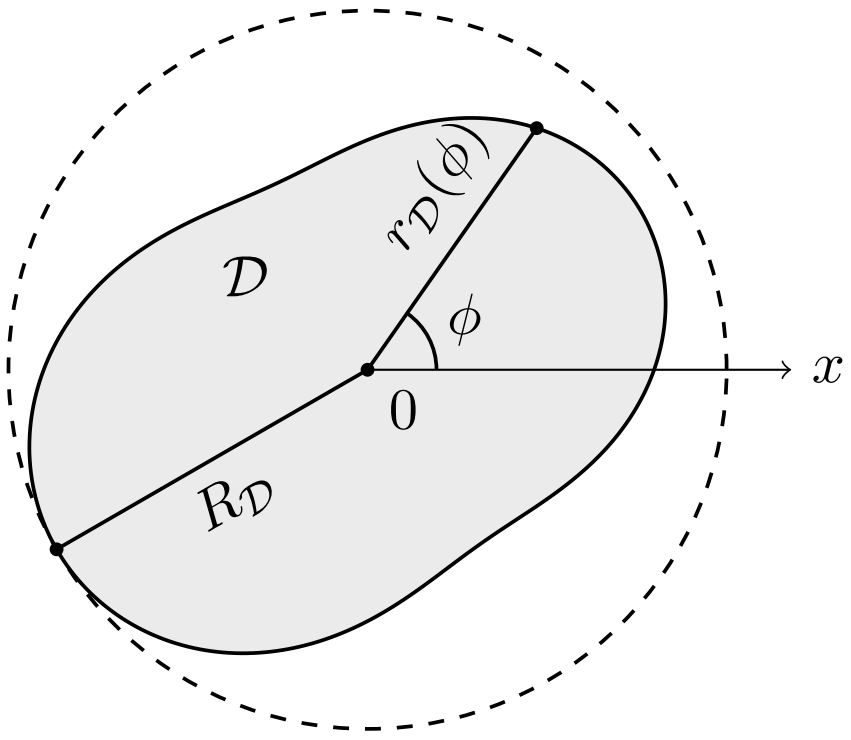

The factor before $\tau_\omega$ in~\eqref{sp:full-v} is the area of $\mathcal D$ divided by the area of the smallest disk centered at the origin that contains $\mathcal D$.
The boundary of this disk is shown by the dashed circle in Figure~\ref{fig:star-shaped-region}.

In addition to angles, we can also use slopes
to describe directions in the first quadrant.
Following~\cite{kumanduri2024slope}, let
$\mathcal{D}^s=\{(x,y):0\le y\le x\le1\}$.
For a Veech surface $(X,\omega)$ and $Q>0$, consider
the slopes of the points in
$\widehat{\Lambda}_\omega\cap Q\mathcal{D}^s$
in the interval $[0,1]$.
Taking $L=1$, we call the resulting gap distribution,
if it exists, the \emph{slope gap distribution} and
denote it by $\mu^s_{(X,\omega)}$.
For comparison, let
$\mathcal{D}^v=\{(x,y):0\le y\le x,\ x^2+y^2\le1\}$.
We consider the arguments of the points in
$\widehat{\Lambda}_\omega\cap Q\mathcal{D}^v$
in the corresponding angular interval $[0,\pi/4]$.
Taking $L=\pi/4$, we denote the resulting visual gap
distribution, if it exists, by $\mu^v_{(X,\omega)}$.
We prove the following equality.

\begin{theorem}\label{coincide theorem}
For every Veech surface $(X,\omega)$, the slope gap distribution $\mu_{(X,\omega)}^s$ and the visual gap distribution $\mu_{(X,\omega)}^v$ exist.
Moreover, both are equal to the canonical distribution, that is, 
\[
    \mu^s_{(X,\omega)}=\mu^v_{(X,\omega)}=\mu^v_{\widehat{\Lambda}_\omega,B}.
\]
\end{theorem}

This equality is not obvious because the change from slope $s$ to angle $\arctan s$ has a nonconstant derivative.
However, by choosing the special regions $\mathcal{D}^s$ and $\mathcal{D}^v$ and taking limits of the normalized gap statistics, we obtain the same distribution.
Theorem~\ref{coincide theorem} is also consistent with the point process description of Fu and Sanchez~\cite{fu2026point}.
Remark~\ref{coincidence comparison} explains the relation between our canonical distribution and their Palm distribution formulation.

By Theorem~\ref{coincide theorem}, the results of Kumanduri,
Sanchez, and Wang~\cite[Theorems~1 and~2]{kumanduri2024slope}
on slope gap distributions for Veech surfaces apply to the canonical distribution.
Thus, the density of the canonical distribution is real analytic except at finitely many points,
and $H_\omega(t)\asymp t^{-2}$ as $t\to\infty$. Here the notation $\asymp$ means that the ratio of the two sides is bounded above and below by two positive constants.
Proposition~\ref{sp:canonical} complements these results by
establishing the continuity of the density and its strict
positivity on $(\tau_\omega,\infty)$.

By~\cite[Theorem~2.1]{osw2025effective}, the slope gap
distribution is the same along the
$\mathrm{SL}(2,\mathbb R)$-orbit of a Veech surface.
In view of Theorem~\ref{coincide theorem}, it is
natural to ask whether the visual gap distribution
associated with an arbitrary star-shaped region has a similar
invariance property.
This suggests three questions for visual gap distributions: what happens when we deform the point set but fix the region, deform the region but fix the point set, or deform both by the same $g\in\mathrm{SL}(2,\mathbb R)$?
By the equivariance property $g\widehat{\Lambda}_\omega=\widehat{\Lambda}_{g\omega}$ (see Section~\ref{sec:slope gap section}), these questions ask whether $\mu_{\widehat{\Lambda}_{g\omega},\mathcal{D}}^v$, $\mu_{\widehat{\Lambda}_\omega,g\mathcal{D}}^v$, and $\mu_{\widehat{\Lambda}_{g\omega},g\mathcal{D}}^v$, respectively, are equal to $\mu_{\widehat{\Lambda}_\omega,\mathcal{D}}^v$.
Note that a simultaneous deformation gives a bijection between the selected points under the same scaling $Q$, but need not preserve their angular gaps.
Thus it is not obvious whether the visual gap distribution is invariant under this simultaneous deformation. 

\begin{theorem}\label{thm:visual-invariance}
    Let $(X,\omega)$ be a Veech surface and $\mathcal{D}$ be a star-shaped region. Then for every $g\in\mathrm{SL}(2,\mathbb R)$, \begin{equation}\label{eq:full-visual-invariance}
        \mu^v_{\widehat{\Lambda}_{g\omega},\mathcal{D}}
        =\mu^v_{\widehat{\Lambda}_\omega,\mathcal{D}}.
    \end{equation}
\end{theorem}

Theorem~\ref{thm:visual-invariance} proves the $\mathrm{SL}(2,\mathbb R)$-invariance for visual gap distributions with the region fixed. Indeed, by \eqref{eq:full-visual-law}, the dependence
on the Veech surface is entirely contained in the
canonical tail function $H_\omega$, which is the same
along the $\mathrm{SL}(2,\mathbb R)$-orbit.

The situation changes when the region is deformed. The key observation is that by Theorem~\ref{whole region endpoint}, the support of the visual gap distribution is sensitive to the shape of the region. In particular, disks centered at the origin are
the only regions that maximize the left endpoint
of the support. An element of $\mathrm{SL}(2,\mathbb R)$ mapping
a disk centered at the origin to a noncircular
ellipse therefore changes the visual gap distribution. This implies the following result.

\begin{proposition}\label{changing observation region}
Let $(X,\omega)$ be a Veech surface, let $B$ be the closed unit disk centered at the origin, and let $g=\diag(\lambda,\lambda^{-1})$ with $\lambda>1$.
Then we have
\begin{equation}
       \mu^v_{\widehat{\Lambda}_\omega,gB}
       \ne\mu^v_{\widehat{\Lambda}_\omega,B}
\end{equation}
and
\begin{equation}
        \mu^v_{\widehat{\Lambda}_{g\omega},gB}\ne\mu^v_{\widehat{\Lambda}_\omega,B}. 
\end{equation}
\end{proposition}
Thus the visual gap distributions need not be invariant
when we only deform the region but fix the point set, or deform them simultaneously.

A natural further question is whether the existence
and invariance results for visual gap distributions
extend beyond Veech surfaces.
More precisely, let $(X,\omega)$ be an arbitrary
translation surface.
Does the visual gap distribution exist in every
star-shaped region and admit an integral formula
analogous to \eqref{eq:full-visual-law}?
Is the resulting distribution invariant under the
$\mathrm{SL}(2,\mathbb R)$-action on the surface
with the region fixed?

\subsection{General point sets and the slope kernel}
Although the main results of this paper concern Veech surfaces, we develop our approach in a more general setting.
Motivated by the study of slope gap distributions for
Veech surfaces, we take the limiting slope gap counts
as our starting point.

Let $\Lambda$ be a closed and discrete subset of $\mathbb{R}^2$ with $0\notin\Lambda$, and let $\widehat{\Lambda}$ be the visible subset. 
For a slope $\beta\in[0,1]$, $\zeta\ge0$ and $Q>0$, we use the slope gap count $\mathcal{F}^s(0,\beta,\zeta,Q)$ to denote the number of
consecutive slope gaps of size at least $\zeta/Q^2$
in the region $\{(Qx,Qy)\in\mathbb{R}^2:0\le x\le1, 0\le y\le \beta x\}$. Then we define the limiting slope gap count by
$F^s(0,\beta,\zeta):=\lim_{Q\to\infty}
Q^{-2}\mathcal{F}^s(0,\beta,\zeta,Q)$
whenever the limit exists. More details can be found in Section~\ref{sec:definitions}.

We assume that $F^s(0,\beta,\zeta)$ exists for every
$\beta\in[0,1]$ and $\zeta\ge0$.
To obtain integral formulae for the gap distributions, we study the contribution of each direction to the limiting slope gap count. Therefore we introduce the \emph{slope kernel}
\[
    K(\beta,\zeta):=\frac{\partial F^s}{\partial\beta}(0,\beta,\zeta).
\]

We further assume a natural density condition on
$\widehat{\Lambda}$, namely uniform planar density
(see Definition~\ref{def:uniform-planar-density}).
This means that, for every bounded region with boundary
of Lebesgue measure zero, the number of points in its
dilates is asymptotically proportional to their area,
with the same proportionality constant. 
We will see that uniform planar density determines the limiting slope
gap counts at $\zeta=0$.
After suitable normalization and rescaling of $\zeta$,
$F^s(0,1,\zeta)$ gives the tail function of the slope
gap distribution associated with $\mathcal{D}^s$.
Uniform planar density also allows us to control the
errors arising from region approximations.

Combined with uniform planar density, the existence of the
limiting slope gap counts yields the following
properties of the slope kernel
(see Proposition~\ref{prop:slope-kernel-properties}).
For almost every $\beta\in[0,1]$, the slope kernel
exists for every $\zeta\ge0$.
It is nonincreasing in $\zeta$, locally Lipschitz
on $(0,\infty)$, and tends to zero as
$\zeta\to\infty$. After normalization, it is therefore the tail
function of a probability measure. By integrating the slope kernel with weights and
rescalings determined by the radial function of the
region, we obtain integral formulae for both slope and visual gap distributions in local star-shaped regions (see Theorem~\ref{general gap formula}).

We also provide a general criterion for the equality of
slope and visual gap distributions.
In general, the slope kernel may depend on the
direction $\beta$.
We call it \emph{direction-independent} if
$K(\beta,\zeta)=K(\zeta)$ for a.e. $\beta\in[0,1]$
and every $\zeta\ge0$.
In Theorem~\ref{thm:general-coincidence}, we show that
if the slope kernel is direction-independent, the slope
gap distribution associated with $\mathcal{D}^s$ equals
the visual gap distribution associated with $\mathcal{D}^v$.

For Veech surfaces, we establish uniform planar density
and the existence of the limiting slope gap counts.
The key to the direction-independence of the slope
kernel is the equidistribution of expanding horocycle
segments.
For a Veech surface $(X,\omega)$ with Veech group
$\Gamma=\mathrm{SL}(X,\omega)$, its orbit under
$G=\mathrm{SL}(2,\mathbb R)$ is closed and can be
identified with the homogeneous space $G/\Gamma$.
Under the geodesic flow, expanding horocycle segments
equidistribute with respect to the Haar probability
measure on $G/\Gamma$ (see~\cite{osw2025effective}).
As a consequence, each direction contributes equally
to the limiting slope gap count.
Thus, the explicit integral formulae for the gap
distributions and the equality between the slope
and visual gap distributions follow from our
general results.

\subsection{Background}
In \cite{boca2000distribution}, Boca, Cobeli, and Zaharescu studied the normalized visual gaps of primitive lattice points of $\mathbb{Z}^2$. They considered dilates of a region star-shaped with respect to the origin to truncate the point set. They gave an integral formula for the visual gap distribution in terms of the radial function of the region. Marklof and Str\"ombergsson studied the directions of visible points in
affine lattices \cite{MS2010distribution} and in regular cut-and-project
sets \cite{MS2015visibility}. In the latter paper, they
also considered the case of non-spherical truncations. 

For translation surfaces, Veech \cite{veech1998siegel} used Siegel measures to prove $L^1$ convergence of normalized counting functions for holonomy vectors associated with cylinders. He also showed the pointwise quadratic asymptotic for these counts on Veech surfaces. In \cite{EM2001asymptotic}, Eskin and Masur proved quadratic asymptotic formulae for the numbers of
cylinders and saddle connections of length at most $Q$ on almost every surface in a stratum. 

While counting problems describe the growth in the
number of cylinders and saddle connections, gap distributions
capture finer information about the spacing of
their directions.
In \cite{athreya2012distribution}, Athreya and Chaika proved the existence of visual gap distributions for almost every translation surface when the truncation region is a disk centered at the origin. They also showed that a translation surface has the no-small-gaps property for saddle connection directions if and only if it is a Veech surface.

The study of slope gaps is related to return times of the horocycle flow to a Poincar\'e section. The classical Farey gap distribution, which is the slope gap distribution of primitive lattice points of $\mathbb{Z}^2$, goes back to Hall \cite{hall1970note}. In \cite{AC2014Poincare}, Athreya and Cheung related Farey gaps to first return times of the horocycle flow on $\mathrm{SL}(2,\mathbb{R})/\mathrm{SL}(2,\mathbb{Z})$ and identified the first return map with the BCZ map \cite{BCZ2001conjecture}. In \cite{panti2015weighted}, Panti used sliding sections for horocycle flows to study weighted Farey sequences. In \cite{athreya2016gap}, Athreya developed a general framework relating slope gap distributions to homogeneous dynamics. In \cite{taha2019bcz}, Taha constructed related sections to study Hecke triangle-group orbits.

Explicit slope gap distributions have been computed for the Golden L, the regular octagon, regular $2n$-gons, the double heptagon, and a ten-square origami \cite{ACL2015gap,uyanik2016distribution,BMMUW2023slope,
AAAMNSZ2025slope,MY2025origami}. In \cite{uyanik2016distribution}, Uyanik and Work also developed section coordinates for general Veech surfaces. Later in \cite{kumanduri2024slope}, Kumanduri, Sanchez, and Wang proved that, with a suitable parametrization of the Poincar\'e section, there are only finitely many winning vectors. They therefore established that the slope gap distribution of Veech surfaces has only finitely many points of non-analyticity. In \cite{osw2025effective}, Osman, Southerland, and Wang obtained effective rates of convergence for slope gap distributions of Veech surfaces. They used equidistribution of expanding horocycle segments. Their Theorem~2.1 also states the $\mathrm{SL}(2,\mathbb{R})$-invariance of the slope gap distribution.

Beyond Veech surfaces, Work \cite{work2020transversal} studied horocycle transversals in strata of the moduli space of translation surfaces. In \cite{sanchez2022gaps}, Sanchez computed slope gap distributions for almost every doubled slit torus. In \cite{fu2026point}, Fu and Sanchez studied angular and slope gap statistics using point processes and Palm distributions. The relation between their formulation and our canonical distribution is discussed in Remark~\ref{coincidence comparison}.

\subsection{Organization}
In Section~\ref{sec:definitions}, we introduce the notation
and preliminary results.
In Section~\ref{calculation section}, we study the slope
kernel and establish the local integral formulae for
general point sets.
In Section~\ref{sec:slope gap section}, we apply these
results to Veech surfaces. We also establish the orbit
invariance of both slope and visual gap distributions
in fixed local star-shaped regions.
In Section~\ref{sec:full-visual-law}, we consider the
visual gap distribution for all directions in the plane
and prove Theorem~\ref{whole region visual gap}.
Finally, in Section~\ref{property section}, we study
the canonical density and the supports of gap distributions,
including the extremal properties of the disk, the
triangle $\mathcal D^s$, and the circular sector
$\mathcal D^v$.

\section{Definitions and conventions}\label{sec:definitions}
\subsection{Visible points and gap counts}
Let $\Lambda$ be a closed and discrete subset of $\mathbb{R}^2$ with $0\notin\Lambda$, and let $\widehat{\Lambda} = \{p \in \Lambda: tp \notin \Lambda,\ \forall t \in (0, 1)\}$ be its visible subset.
For a bounded region $\mathcal{D}$ contained in
$\{(x,y)\in\mathbb{R}^2:0\le y\le x\}$ and
star-shaped with respect to the origin, set $\mathcal{P}(\mathcal{D}, Q)=\widehat{\Lambda} \cap Q \mathcal{D}$ for $Q > 0$.
Since $Q\mathcal{D}$ is a bounded region and $\widehat{\Lambda}$ is closed and discrete, we obtain that $\mathcal{P}(\mathcal{D}, Q)$ is finite.
Write $N(\mathcal{D}, Q)=\# \mathcal{P}(\mathcal{D}, Q)$.
We will write $N(Q)=N(\mathcal{D},Q)$ when the region is clear.
Then we can order the elements in $\mathcal{P}(\mathcal{D}, Q)$ by their slopes as follows:
\[
    \mathcal{P}(\mathcal{D}, Q)=\{(x_i, y_i): 0 \le s_1 < \cdots <s_{N(Q)} \le 1, s_i=\dfrac{y_i}{x_i}, 1\le i \le N(Q) \}.
\]
For $p=(x,y)\ne0$, write $\vartheta(p)=\arg(x+\mathrm{i}y)\in[0,2\pi)$ and, when $x\ne0$, $s(p)=y/x$.
For $0\le y\le x$ and $p\ne0$, $\vartheta(p)=\arctan s(p)$.
Write $p_i=(x_i,y_i)$ in the ordering above.
For $Q>0$ and $\zeta\ge0$, define the \emph{slope gap count} by
\begin{equation}\label{eq:slope-gap-count}
    \mathcal{F}^s_{\widehat{\Lambda},\mathcal{D}}(\zeta, Q)=\# \{1 \le i \le N(Q)-1:Q^2(s(p_{i+1})-s(p_{i})) \ge \zeta \},
\end{equation}
and the \emph{visual gap count} by
\begin{equation}\label{eq:visual-gap-count}
    \mathcal{F}^v_{\widehat{\Lambda},\mathcal{D}}(\zeta, Q)=\# \{1 \le i \le N(Q)-1:Q^2(\vartheta(p_{i+1})-\vartheta(p_{i})) \ge \zeta \}.
\end{equation}
When the point set is fixed, we omit $\widehat{\Lambda}$ from the subscript.
For $0\le\alpha\le\beta\le1$ and $c>0$, let $T_{\alpha,\beta,c}$ be the triangle bounded by $y=\alpha x$, $y=\beta x$, and $x=c$. Here $T_{\alpha,\alpha,c}$ is a segment and can be viewed as a degenerate triangle. 
Set $\theta=\arctan\alpha$ and $\phi=\arctan\beta$.
Recall the regions $\mathcal{D}^s$ and $\mathcal{D}^v$ defined in Section~\ref{sec:introduction}:
\[
 \mathcal{D}^s=T_{0,1,1},\qquad
 \mathcal{D}^v=\{(x,y):0\le y\le x,\ x^2+y^2\le1\}.
\]
We abbreviate the gap counts in the triangle $T_{\alpha, \beta, 1}$ by
\[
    \begin{aligned}
        \mathcal{F}^s(\alpha, \beta, \zeta, Q) &= \mathcal{F}_{T_{\alpha, \beta, 1}}^s(\zeta, Q),\\
        \mathcal{F}^v(\theta, \phi, \zeta, Q) &= \mathcal{F}_{T_{\alpha, \beta, 1}}^v(\zeta, Q).
    \end{aligned}
\]

For fewer than two selected points, both gap counts are defined to be zero.
We also set $\mathcal{F}^s(\alpha,\alpha,\zeta,Q)=0$ and $\mathcal{F}^v(\theta,\theta,\zeta,Q)=0$.

\begin{lemma}\label{gap count stability}
For a finite set $A=\{\xi_1<\cdots<\xi_N\}\subseteq\mathbb R$ and $\zeta\ge0$, define
\[
G_\zeta(A)
=\#\{1\le i\le N-1:\xi_{i+1}-\xi_i\ge\zeta\},
\]
with $G_\zeta(A)=0$ when $\#A<2$.
Then the following statements hold:
\begin{enumerate}[label=(\arabic*)]
    \item If $A\subseteq B\subseteq\mathbb R$ are finite sets, then
    \[
    |G_\zeta(B)-G_\zeta(A)|
    \le\#(B\setminus A).
    \]

    \item Let $\alpha_0<\cdots<\alpha_{n+1}$, and let $A\subseteq[\alpha_0,\alpha_{n+1}]$ be finite.
    Then
    \[
    \left|
    G_\zeta(A)
    -\sum_{j=0}^n
    G_\zeta\bigl(A\cap[\alpha_j,\alpha_{j+1}]\bigr)
    \right|\le n.
    \]
\end{enumerate}
\end{lemma}

\begin{proof}
    For (1), we apply induction on $n=\#(B\setminus A)$. When $n=0$, both sides of the inequality are zero. Suppose the claim holds for $n=k$, and consider $n=k+1$. Choose $\xi\in B\setminus A$ and set $A'=B\setminus\{\xi\}$. By the induction hypothesis, we have
    \[
        |G_\zeta(A')-G_\zeta(A)|\le k.
    \]
    If $\# A'<2$, then $|G_\zeta(B)-G_\zeta(A')|\le1$. Otherwise, we can write $A'=\{\xi_1<\cdots<\xi_M\}$ with $M\ge2$. If $\xi<\xi_1$ or $\xi>\xi_M$, then $|G_\zeta(B)-G_\zeta(A')|\le1$. If $\xi_i<\xi<\xi_{i+1}$ for some $1\le i\le M-1$, we need to analyze the gap $\xi_{i+1}-\xi_i$. If $\xi_{i+1}-\xi_{i}<\zeta$, then $|G_\zeta(B)-G_\zeta(A')|=0$. If $\xi_{i+1}-\xi_{i}\ge\zeta$, the gaps $\xi-\xi_i$ and $\xi_{i+1}-\xi$ will contribute 0, 1 or 2 gaps with length at least $\zeta$. Thus, $|G_\zeta(B)-G_\zeta(A')|\le1$. Finally, by the triangle inequality, the conclusion holds.

    For (2), we apply induction on $n$. When $n=0$, it holds directly. Suppose the claim holds for $n=k$, and consider $n=k+1$. By the induction hypothesis, we have 
    \[
        \left|G_\zeta(A)-G_\zeta(A\cap[\alpha_0,\alpha_2])-\sum_{j=2}^{k+1} G_\zeta(A\cap[\alpha_j,\alpha_{j+1}])\right|\le k.
    \]
    If $\alpha_1\in A$, then $G_\zeta(A\cap[\alpha_0,\alpha_2])=G_\zeta(A\cap[\alpha_0,\alpha_1])+G_\zeta(A\cap[\alpha_1,\alpha_2])$. For the case of $\alpha_1\notin A$, if $A\cap[\alpha_0,\alpha_2]$ lies on one side of $\alpha_1$, then $G_\zeta(A\cap[\alpha_0,\alpha_2])=G_\zeta(A\cap[\alpha_0,\alpha_1])+G_\zeta(A\cap[\alpha_1,\alpha_2])$. Otherwise, there is exactly one gap of $A$ divided by $\alpha_1$. Thus, $|G_\zeta(A\cap[\alpha_0,\alpha_2])-G_\zeta(A\cap[\alpha_0,\alpha_1])-G_\zeta(A\cap[\alpha_1,\alpha_2])|\le1$. Finally, by the triangle inequality, the conclusion holds.
\end{proof}

For $0<\alpha<\beta\le1$, apply Lemma~\ref{gap count stability}(2) to the slopes of the points in $\widehat{\Lambda}\cap T_{0,\beta,Q}$, dividing $[0,\beta]$ at $\alpha$ and replacing $\zeta$ in the lemma by $\zeta/Q^2$.
Together with the convention for intervals with equal endpoints, this gives, for $0\le\alpha\le\beta\le1$, $Q>0$, and $\zeta\ge0$,
\begin{equation}\label{finite interval additivity}
\left|
\mathcal F^s(0,\beta,\zeta,Q)
-\mathcal F^s(0,\alpha,\zeta,Q)
-\mathcal F^s(\alpha,\beta,\zeta,Q)
\right|\le1.
\end{equation}
Both parts of Lemma~\ref{gap count stability} also apply to visual gap counts: we take the finite sets to consist of the arguments of the selected vectors and replace $\zeta$ in the lemma by $\zeta/Q^2$.
In particular, for $0\le\theta\le\phi\le\pi/4$,
\begin{equation}\label{eq:angular-interval-additivity}
\left|
\mathcal F^v(0,\phi,\zeta,Q)
-\mathcal F^v(0,\theta,\zeta,Q)
-\mathcal F^v(\theta,\phi,\zeta,Q)
\right|\le1.
\end{equation}

When the following limits exist, we call them the \emph{limiting slope gap count}
and the \emph{limiting visual gap count}, respectively:
\begin{equation}\label{eq:limiting-gap-counts}
 F_{\widehat{\Lambda},\mathcal{D}}^s(\zeta)=\lim_{Q\to\infty}Q^{-2}\mathcal F_{\widehat{\Lambda},\mathcal{D}}^s(\zeta,Q),
 \qquad
 F_{\widehat{\Lambda},\mathcal{D}}^v(\zeta)=\lim_{Q\to\infty}Q^{-2}\mathcal F_{\widehat{\Lambda},\mathcal{D}}^v(\zeta,Q).
\end{equation}
We likewise omit the point-set subscript from the limiting counts when the point set is fixed.
For the triangle $T_{\alpha,\beta,1}$, we write
$F^s(\alpha,\beta,\zeta)=F^s_{T_{\alpha,\beta,1}}(\zeta)$ for brevity.

The gap counts and the limiting gap counts above are defined for a bounded region $\mathcal{D}$ contained in
$\{(x,y)\in\mathbb{R}^2:0\le y\le x\}$ and
star-shaped with respect to the origin.
For the integral formulae in Section~\ref{calculation section}, we will use the following class of regions.

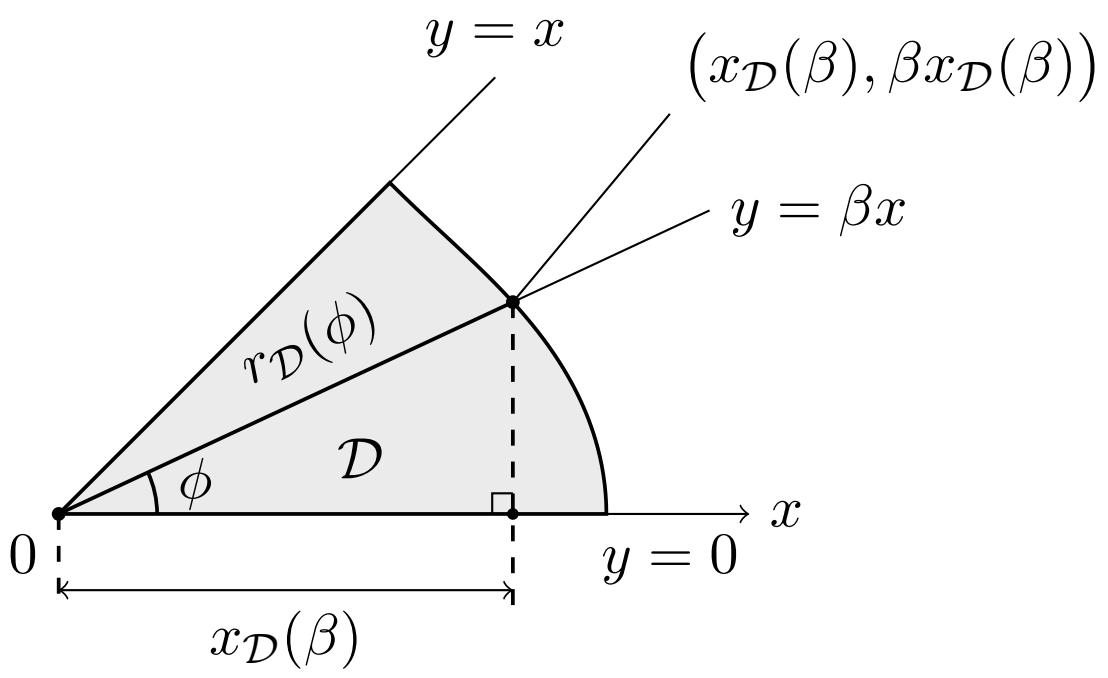
\begin{figure}[htbp]
\centering
\begin{tikzpicture}[x=1.05cm,y=1.05cm,line width=0.7pt]
    \pgfmathdeclarefunction{localregionradius}{1}{%
        \pgfmathparse{3.2+0.25*cos(4*#1)}%
    }
    \pgfmathsetmacro{\localangle}{25}
    \pgfmathsetmacro{\localradius}{localregionradius(\localangle)}
    \pgfmathsetmacro{\localx}{\localradius*cos(\localangle)}
    \pgfmathsetmacro{\localy}{\localradius*sin(\localangle)}
    \coordinate (O) at (0,0);
    \coordinate (P) at (\localx,\localy);
    \coordinate (H) at (\localx,0);
    \filldraw[fill=black!8,draw=black] (O) --
        plot[domain=0:45,samples=91,variable=\t]
        ({localregionradius(\t)*cos(\t)},{localregionradius(\t)*sin(\t)})
        -- cycle;
    \draw[->,thin] (O) -- (4.35,0) node[right] {$x$};
    \draw[thin] (O) -- (2.75,2.75) node[above] {$y=x$};
    \node[below] at (3.85,0) {$y=0$};
    \draw (O) -- (P)
        node[pos=0.60,above,sloped] {$r_{\mathcal D}(\phi)$};
    \draw[thin] (P) -- (4.1,{4.1*tan(\localangle)})
        node[right] {$y=\beta x$};
    \draw[dashed] (P) -- (H) -- (\localx,-0.60);
    \draw[dashed] (O) -- (0,-0.60);
    \draw[<->,thin] (0,-0.48) -- (\localx,-0.48)
        node[midway,below] {$x_{\mathcal D}(\beta)$};
    \draw[thin] (\localx,0.13) -- ({\localx-0.13},0.13)
        -- ({\localx-0.13},0);
    \draw (0.62,0) arc[start angle=0,end angle=\localangle,radius=0.62];
    \node at (12.5:0.88) {$\phi$};
    \node at (1.90,0.35) {$\mathcal D$};
    \draw[thin] (P) -- (3.85,2.52)
        node[above right,inner sep=2pt]
        {$\bigl(x_{\mathcal D}(\beta),\beta x_{\mathcal D}(\beta)\bigr)$};
    \fill (O) circle[radius=1.3pt] node[below left] {$0$};
    \fill (P) circle[radius=1.3pt];
    \fill (H) circle[radius=1.1pt];
\end{tikzpicture}
\caption{A local star-shaped region $\mathcal D$.
For $\phi=\arctan\beta$, the horizontal projection of the radial segment has length
$x_{\mathcal D}(\beta)=r_{\mathcal D}(\phi)\cos\phi$.}
\label{fig:local-star-shaped-region}
\end{figure}

\begin{definition}
\label{def:local-star-shaped-region}
A region $\mathcal{D}$ is called a \emph{local star-shaped region} if
\[
 \mathcal{D}=\{r(\cos\phi,\sin\phi):
 0\le\phi\le\pi/4,\ 0\le r\le r_{\mathcal{D}}(\phi)\},
\]
where $r_{\mathcal{D}}:[0,\pi/4]\to(0,\infty)$ is continuous.
\end{definition}
In particular, $\mathcal{D}$ is compact and has positive area.
We parametrize its outer boundary by slope as
\[
\beta\longmapsto
\bigl(x_{\mathcal{D}}(\beta),\beta x_{\mathcal{D}}(\beta)\bigr),
\qquad 0\le\beta\le1,
\]
where
\begin{equation}\label{eq:slope-radial-boundary}
x_{\mathcal{D}}(\beta)
=\frac{r_{\mathcal{D}}(\arctan\beta)}{\sqrt{1+\beta^2}}.
\end{equation}
Figure~\ref{fig:local-star-shaped-region} illustrates a local star-shaped region and the relation between the radial and slope parametrizations.

\subsection{Normalization and weak convergence}
We write $\Rightarrow$ for weak convergence of probability measures. This means that we use bounded continuous functions as test functions.

We recall the definition of a gap distribution given in Section~\ref{sec:introduction}.
Let $L>0$ and $0\le \xi_1(Q)<\cdots<\xi_{N(Q)}(Q)\le L$, with $N(Q)\ge2$ for all sufficiently large $Q$.
Define $\eta_i(Q)=(N(Q)-1)(\xi_{i+1}(Q)-\xi_i(Q))/L$.
The empirical probability measure of the normalized gaps is
\[
    \mu_Q = \frac{1}{N(Q)-1}\sum_{i=1}^{N(Q)-1}\delta_{\eta_i(Q)}.
\]
Here $\delta_z$ is the Dirac probability measure at $z$.
If $\mu_Q$ converges weakly to a probability measure $\mu$ on $[0,\infty)$ as $Q \to \infty$, we call $\mu$ the gap distribution.
Let $\mathcal{D}$ be a local star-shaped region.
Consider the slopes and arguments of the point set $\widehat{\Lambda}\cap Q\mathcal{D}$. We denote the resulting slope gap distribution and visual gap distribution by $\mu^s_{\widehat{\Lambda},\mathcal{D}}$ and $\mu^v_{\widehat{\Lambda},\mathcal{D}}$, respectively, if the limiting distributions exist.
We will take $L=1$ for slope gaps and $L=\pi/4$ for visual gaps.

\begin{lemma}\label{lem:threshold-perturbation}
    Let $L>0$ and let $0\le \xi_1(Q)<\cdots<\xi_{N(Q)}(Q)\le L$.
    Suppose $\varepsilon(Q)\in\mathbb{R}$ and tends to 0 as $Q\to\infty$.
    For $\zeta\ge0$, set
    \[
        \mathcal{F}(\zeta, Q) = \#\{1 \le i \le N(Q)-1:Q^2(\xi_{i+1}(Q)-\xi_i(Q)) \ge \zeta\},
    \]
    \[
        \mathcal{F}_\varepsilon(\zeta, Q) = \#\{1 \le i \le N(Q)-1:Q^2(\xi_{i+1}(Q)-\xi_i(Q)) \ge \zeta+\varepsilon(Q)\}.
    \]
    Suppose that $F(\zeta)=\lim_{Q \to \infty}Q^{-2}\mathcal{F}(\zeta, Q)$ exists for every $\zeta\geq0$.
    Then at every continuity point $\zeta$ of $F$, we have
    \[
        \lim_{Q \to \infty}\frac{1}{Q^2}\mathcal{F}_\varepsilon(\zeta, Q) = F(\zeta).
    \]
\end{lemma}
\begin{proof}
    Given $\delta>0$, there exists $Q_0>0$ such that for all $Q\ge Q_0$, we have $|\varepsilon(Q)|<\delta$. Noting that $\mathcal{F}_\varepsilon(\zeta, Q)$ is nonincreasing in $\zeta$, we have
    \[
        \mathcal F(\zeta+\delta,Q)\le\mathcal F_\varepsilon(\zeta,Q)
        \le\mathcal F(\max\{0,\zeta-\delta\},Q).
    \]
    Then we divide all the terms by $Q^2$ and take lower and upper limits as $Q\to\infty$. We obtain that
    \[
    F(\zeta+\delta)
    \le \liminf_{Q\to\infty}Q^{-2}\mathcal F_\varepsilon(\zeta,Q)
    \le \limsup_{Q\to\infty}Q^{-2}\mathcal F_\varepsilon(\zeta,Q)
    \le F(\max\{0,\zeta-\delta\}).
    \]
    Since $\zeta$ is a continuity point of $F$, the claim follows by letting $\delta\to 0$. 
\end{proof}

\begin{lemma}\label{counting to probability}
Let $L>0$. Let $d_1(Q),\ldots,d_{m(Q)}(Q)>0$ satisfy $\sum_i d_i(Q)\le L$ and $m(Q)/Q^2\to C>0$ as $Q\to\infty$.
Suppose
\[
 F(\zeta)=\lim_{Q\to\infty}\frac1{Q^2}
       \#\{1\le i\le m(Q):Q^2d_i(Q)\ge \zeta\}
\]
exists for every $\zeta\ge0$ and is continuous on $(0,\infty)$.
Then the empirical probability measures
\[
 \mu_Q=\frac1{m(Q)}\sum_{i=1}^{m(Q)}\delta_{m(Q)d_i(Q)/L}
\]
converge weakly to a probability measure $\mu$ on $[0,\infty)$.
Moreover, the tail function is
\begin{equation}\label{eq:count-to-probability}
 \mu([t,\infty))=\frac1C F(t/\lambda),
\end{equation}
where $\lambda=C/L$ and $t\ge0$.
\end{lemma}
\begin{proof}
    Noting that $\#\{1\le i\le m(Q):Q^2d_i(Q)\ge 0\}=m(Q)$, we have $F(0)=C$. Let $\lambda_Q=m(Q)/(Q^2L)$. Then $\lambda_Q\to\lambda$ as $Q\to\infty$. The empirical tail function equals
    \[
    \mu_Q([t,\infty))=\frac1{m(Q)}
        \#\{1\le i\le m(Q):Q^2d_i(Q)\ge t/\lambda_Q\}
    \]
    for every $t\ge0$.
    Set $\xi_1(Q)=0$ and $\xi_{i+1}(Q)=\sum_{j=1}^i d_j(Q)$ for
    $1\le i\le m(Q)$. Since $F$ is continuous on $(0,\infty)$, by Lemma~\ref{lem:threshold-perturbation}, we have for every $t>0$,
    \[
    \begin{aligned}
       \lim_{Q\to\infty}\mu_Q([t,\infty))
       &=\lim_{Q\to\infty}\frac{1}{CQ^2}\#\{1\le i\le m(Q):Q^2d_i(Q)\ge t/\lambda\}\\
       &=\frac1C F(t/\lambda).
    \end{aligned}
    \]
    For $\zeta>0$, we have
    \[
        \zeta\#\{1\le i\le m(Q):Q^2d_i(Q)\ge\zeta\}\le Q^2\sum_i d_i(Q)\le Q^2L.
    \]
    Thus, $F(\zeta)\le L/\zeta$ and $F(\zeta)\to 0$ as $\zeta\to\infty$. 
    
    Set $\mu([t,\infty))=C^{-1}F(t/\lambda)$ for every $t\ge0$. Note that $F$ is nonincreasing, continuous on $(0,\infty)$, and $F(0)=C$. Thus, $\mu$ is a probability measure on $[0,\infty)$. Since $\mu_Q([t,\infty))$ converges to $\mu([t,\infty))$ for every $t\ge0$ as $Q\to\infty$, we obtain $\mu_Q\Rightarrow\mu$.
\end{proof}
From the proof of Lemma~\ref{counting to probability}, we see that the limiting probability measure $\mu$ is atomless on $(0,\infty)$. The only possible atom is at $0$, with mass
\[
    \mu(\{0\})=1-\frac{1}{C}F(0+).
\]

\section{Gap distributions in local star-shaped regions}\label{calculation section}
In this section, we derive integral formulae for the slope and visual gap distributions in local star-shaped regions from the limiting slope gap counts.
\subsection{The slope kernel and uniform planar density}
Let $\Lambda$ be a closed and discrete subset of $\mathbb{R}^2$ with $0\notin\Lambda$.
Suppose the limits
\[
 F^s(0,\beta,\zeta)=\lim_{Q\to\infty}Q^{-2}\mathcal F^s(0,\beta,\zeta,Q)
\]
exist for $0\le\beta\le1$ and $\zeta\ge0$, with $F^s(0,0,\zeta)=0$.
By~\eqref{finite interval additivity}, this is equivalent to existence on every subinterval, and
\begin{equation}\label{limit interval additivity}
 F^s(\alpha,\beta,\zeta)=F^s(0,\beta,\zeta)-F^s(0,\alpha,\zeta)
\end{equation}
for every $0\le\alpha<\beta\le1$ and $\zeta\ge0$.

To describe the contribution of each direction to the
limiting slope gap count, we define the \emph{slope kernel}
of $\widehat{\Lambda}$, whenever the partial derivative
exists, by
\begin{equation}\label{eq:general-slope-kernel-definition}
    K(\beta,\zeta)
    :=\frac{\partial F^s}{\partial\beta}(0,\beta,\zeta),
\end{equation}
where $0\le\beta\le1$ and $\zeta\ge0$.
Endpoint derivatives in $\beta$ are one-sided. As we shall see, the slope kernel serves as the integral
kernel in the formulae for the limiting gap counts.
We call the slope kernel \emph{direction-independent} if there
exists a function $K(\zeta)$ such that
\begin{equation}\label{eq:general-direction-independent-slope-kernel}
    K(\beta,\zeta)=K(\zeta)
\end{equation}
for a.e. $\beta\in[0,1]$ and every $\zeta\ge0$.

In order to control the number of points in bounded domains, we introduce the following definition.
\begin{definition}\label{def:uniform-planar-density}
Let $\Lambda$ be a closed and discrete subset of $\mathbb{R}^2$. We say that $\Lambda$ has \emph{uniform planar density} if there exists a positive and finite constant $c(\Lambda)$ such that for every bounded region $\mathcal{D}$ with $\leb_{\mathbb{R}^2}(\partial \mathcal D)=0$,
\begin{equation}\label{eq:uniform-planar-density}
\lim_{Q\to\infty}
\frac{\#(\Lambda\cap Q\mathcal{D})}{Q^2}
=c(\Lambda)\mathrm{Area}(\mathcal{D}).
\end{equation}
We also call this $c(\Lambda)$ the uniform planar density of $\Lambda$.
\end{definition}
By continuity of the radial function and Fubini's
theorem in polar coordinates, both star-shaped
regions and local star-shaped regions satisfy
$\leb_{\mathbb R^2}(\partial\mathcal D)=0$.

Uniform planar density of $\widehat{\Lambda}$ already guarantees the existence of the limiting slope gap counts at $\zeta=0$, with
\[
    F^s(0,\beta,0)=\lim_{Q\to\infty}Q^{-2}\#(\widehat{\Lambda}\cap QT_{0,\beta,1})=\frac{c(\widehat{\Lambda})}{2}\beta
\]
for every $\beta\in[0,1]$.
Assuming in addition that $F^s(0,\beta,\zeta)$ exists
for every $\beta\in[0,1]$ and $\zeta>0$, we obtain
the following properties of the slope kernel. 

\begin{proposition}\label{prop:slope-kernel-properties}
    Suppose that $\widehat{\Lambda}$ has a uniform planar density $c(\widehat{\Lambda})$ and that the limiting slope gap count $F^s(0,\beta,\zeta)$ exists for all $(\beta,\zeta)\in[0,1]\times[0,\infty)$. Then the following statements hold:
    \begin{enumerate}[label=(\arabic*)]
        \item Given $\zeta\ge0$, the limiting slope gap count $F^s(0,\beta,\zeta)$ is $c(\widehat{\Lambda})/2$-Lipschitz in $\beta\in[0,1]$.
        \item For a.e. $\beta\in[0,1]$, the slope kernel $K(\beta,\zeta)$ exists for every $\zeta\ge0$. Moreover, we have for every such $\beta$, 
        \begin{equation}\label{eq:slope-kernel-zero}
            K(\beta,0)=\frac{c(\widehat{\Lambda})}{2},
        \end{equation}
        and
        \begin{equation}\label{eq:slope-kernel-bounds}
            0\le K(\beta,\zeta)\le\min\left\{\frac{c(\widehat{\Lambda})}{2},\frac{1}{\zeta}\right\}
        \end{equation}
        for every $\zeta>0$.
        \item For every such $\beta$ as in (2), we have
        \begin{equation}\label{eq:slope-kernel-local-Lipschitz}
            0\le K(\beta,\zeta_1)-K(\beta,\zeta_2)\le c(\widehat{\Lambda})\frac{\zeta_2-\zeta_1}{\zeta_2}
        \end{equation}
        for every $0<\zeta_1<\zeta_2$. That is, $K(\beta,\zeta)$ is nonincreasing and locally Lipschitz in $\zeta\in(0,\infty)$.
        \item For every $0\le\alpha<\beta\le1$ and $\zeta\ge0$, we have
        \begin{equation}\label{eq:slope-kernel-integral}
            F^s(\alpha,\beta,\zeta)=\int_\alpha^\beta K(\gamma,\zeta)\,\dd\gamma.
        \end{equation}
    \end{enumerate}
\end{proposition}
\begin{proof}
    For (1), we have for every $\zeta\ge0$, $Q>0$ and $0\le\alpha<\beta\le1$, 
    \[
        0\le\mathcal{F}^s(\alpha,\beta,\zeta,Q)\le\#(\widehat{\Lambda}\cap QT_{\alpha,\beta,1}).
    \] 
    Thus, by the uniform planar density of $\widehat{\Lambda}$ and \eqref{limit interval additivity}, we have
    \begin{equation}\label{eq:upper-bound-for-Fs}
        0\le F^s(\alpha,\beta,\zeta)\le\frac{c(\widehat{\Lambda})}{2}(\beta-\alpha).
    \end{equation}
    This proves (1). 

    We prove (2) and (3) together. For any $0\le\alpha<\beta\le1$, we have 
    \[
        F^s(\alpha,\beta,0)=\lim_{Q\to\infty}Q^{-2}\#(\widehat{\Lambda}\cap QT_{\alpha,\beta,1})=\frac{c(\widehat{\Lambda})}{2}(\beta-\alpha).
    \]
    This implies that $K(\beta,0)=c(\widehat{\Lambda})/2$ for every $\beta\in[0,1]$. 

    By (1), the Lipschitz property shows that given $\zeta\ge0$, the partial derivative $K(\beta,\zeta)$ exists for a.e. $\beta\in[0,1]$. Now set
    \[
        A=\bigcap_{\zeta\in\mathbb{Q}_{\ge0}}\{\beta\in(0,1):K(\beta,\zeta)\text{ exists}\}.
    \]
    Then $A$ has full measure in $[0,1]$. By Lemma~\ref{gap count stability}(1), we have for every $0\le\alpha<\beta\le1$, $\zeta>0$, $Q>0$ and $0<q<1$,
    \[
        |\mathcal{F}^s_{T_{\alpha,\beta,1}}(\zeta,Q)-\mathcal{F}^s_{T_{\alpha,\beta,q}}(\zeta,Q)|\le\#(\widehat{\Lambda}\cap Q(T_{\alpha,\beta,1}\setminus T_{\alpha,\beta,q})).
    \]
    Note that $\mathcal{F}^s_{T_{\alpha,\beta,q}}(\zeta,Q)=\mathcal{F}^s(\alpha,\beta,q^2\zeta,qQ)$. After dividing by $Q^2$, taking the limit as $Q\to\infty$ and applying the uniform planar density $c(\widehat{\Lambda})$, we have
    \begin{equation}\label{eq:Fs-difference-estimate}
        |F^s(\alpha,\beta,\zeta)-q^2F^s(\alpha,\beta,q^2\zeta)|\le\frac{c(\widehat{\Lambda})}{2}(1-q^2)(\beta-\alpha).
    \end{equation}
    Let $0\le\alpha<\beta\le1$ and $0<\zeta_1<\zeta_2$. Set $q=\sqrt{\zeta_1/\zeta_2}$. Then by \eqref{eq:upper-bound-for-Fs} and \eqref{eq:Fs-difference-estimate}, we have
    \begin{equation}\label{eq:Fs-threshold-estimate}
        \begin{aligned}
            0&\le F^s(\alpha,\beta,\zeta_1)-F^s(\alpha,\beta,\zeta_2)\\
            &\le (1-q^2)F^s(\alpha,\beta,\zeta_1)+|F^s(\alpha,\beta,\zeta_2)-q^2F^s(\alpha,\beta,q^2\zeta_2)|\\
            &\le (1-q^2)\frac{c(\widehat{\Lambda})}{2}(\beta-\alpha)+\frac{c(\widehat{\Lambda})}{2}(1-q^2)(\beta-\alpha)\\
            &=c(\widehat{\Lambda})\frac{\zeta_2-\zeta_1}{\zeta_2}(\beta-\alpha).
        \end{aligned}
    \end{equation}
    Dividing by $\beta-\alpha$ and letting $\alpha\to\beta^-$,
    we obtain that for every $\beta\in A$ and
    $\zeta_1,\zeta_2\in\mathbb{Q}$ with $0<\zeta_1<\zeta_2$,
    \[
        0\le K(\beta,\zeta_1)-K(\beta,\zeta_2)\le c(\widehat{\Lambda})\frac{\zeta_2-\zeta_1}{\zeta_2}.
    \]

    Fix $\beta\in A$. We can then extend the map $\zeta\mapsto K(\beta,\zeta)$ on $\zeta\in\mathbb{Q}_{>0}$ to a nonincreasing continuous function on $(0,\infty)$ by defining 
    \[
        \widetilde{K}(\beta,\zeta)
        =\lim_{\substack{\zeta'\to\zeta\\
            \zeta'\in\mathbb{Q}_{>0}}}
        K(\beta,\zeta')
    \] for every $\zeta>0$. For any $\zeta>0$, choose a sequence $\{\zeta_n\}_{n\ge 1}\subseteq\mathbb{Q}_{>0}$ such that $\zeta_n\uparrow\zeta$ as $n\to\infty$. By \eqref{eq:Fs-threshold-estimate}, we have
    \[
        \frac{F^s(\beta,\beta+h,\zeta_n)}{h}-c(\widehat{\Lambda})\frac{\zeta-\zeta_n}{\zeta}\le\frac{F^s(\beta,\beta+h,\zeta)}{h}\le\frac{F^s(\beta,\beta+h,\zeta_n)}{h}
    \]
    for all sufficiently small $h>0$. Taking lower and upper limits as $h\to0^+$, we obtain that
    \[
        K(\beta,\zeta_n)-c(\widehat{\Lambda})\frac{\zeta-\zeta_n}{\zeta}\le \liminf_{h\to0^+}\frac{F^s(\beta,\beta+h,\zeta)}{h}\le \limsup_{h\to0^+}\frac{F^s(\beta,\beta+h,\zeta)}{h}\le K(\beta,\zeta_n).
    \]
    Then letting $n\to\infty$, we have
    \[
        \lim_{h\to0^+}\frac{F^s(\beta,\beta+h,\zeta)}{h}=\widetilde{K}(\beta,\zeta).
    \]
    The left derivative can be obtained similarly by considering $F^s(\beta-h,\beta,\zeta)/h$ as $h\to0^+$. Thus, we have $K(\beta,\zeta)=\partial_\beta F^s(0,\beta,\zeta)=\widetilde{K}(\beta,\zeta)$ for every $\beta\in A$ and $\zeta>0$. Noting that $K(\beta,0)=c(\widehat{\Lambda})/2$ for all $\beta\in[0,1]$, we obtain the existence claim of (2). By continuity, the estimate for rational $0<\zeta_1<\zeta_2$ extends to all positive real numbers. This proves (3).

    Consider $\beta\in A$. By \eqref{eq:upper-bound-for-Fs}, we have
    \[
        0\le K(\beta,\zeta)\le\frac{c(\widehat{\Lambda})}{2}
    \]
    for every $\zeta>0$. Using the notation in \eqref{eq:slope-gap-count}, we have for $0\le\alpha<\beta\le1$, $\zeta>0$ and $Q>0$, 
    \[
    \begin{aligned}
        \mathcal{F}^s(\alpha,\beta,\zeta,Q)
        &=\#\{1 \le i \le N(Q)-1: Q^2(s(p_{i+1})-s(p_{i}))\ge \zeta\}\\
        &\le \sum_{i=1}^{N(Q)-1}\frac{Q^2(s(p_{i+1})-s(p_{i}))}{\zeta}\\
        &\le\frac{Q^2(\beta-\alpha)}{\zeta}.
    \end{aligned}       
    \]
    Thus, we have
    \[
        \frac{F^s(\alpha,\beta,\zeta)}{\beta-\alpha}\le\frac{1}{\zeta}.
    \]
    When $\beta\in A$ and $\zeta>0$, we obtain that $K(\beta,\zeta)\le1/\zeta$ and (2) follows.

    Finally, (4) follows directly from the Lipschitz property in (1) and the fundamental theorem of calculus for absolutely continuous functions.
\end{proof}
It follows from Proposition~\ref{prop:slope-kernel-properties}(2)
and (3) that for almost every $\beta\in[0,1]$,
the slope kernel $K(\beta,\zeta)$ is, after normalization,
the tail function of a probability measure on $[0,\infty)$.

\subsection{Boundary approximation and limiting gap counts}
Based on the idea of \cite{boca2000distribution}, we approximate any local star-shaped region $\mathcal{D}$ by the union of triangle regions $T_{\alpha,\beta,c}$ with $0\le\alpha<\beta\le1$ and $c>0$. The following lemma compares slope and visual gap counts in these triangles.
\begin{lemma}\label{vs lem}
    Let $0\le\phi_-<\phi_+\le\pi/4$, $\zeta\ge0$, $Q>0$, and $\beta_\pm=\tan\phi_\pm$.
    Then
    \begin{equation}
        \mathcal{F}^s(\beta_-, \beta_+, (1+\beta_+^2)\zeta,Q)\le \mathcal{F}^v(\phi_-, \phi_+, \zeta, Q)\le \mathcal{F}^s(\beta_-, \beta_+, (1+\beta_-^2)\zeta,Q).
    \end{equation}
\end{lemma}
\begin{proof}
    Order the points of $\widehat{\Lambda}\cap QT_{\beta_-,\beta_+,1}$ by slope, and write $\beta_i=s(p_i)$ and $\phi_i=\vartheta(p_i)$.
    The mean value theorem gives
    \begin{equation}\label{rel of vs}
        \dfrac{\beta_{i+1}-\beta_{i}}{1+\beta_+^2} \le \phi_{i+1}-\phi_i \le \dfrac{\beta_{i+1}-\beta_{i}}{1+\beta_-^2}.
    \end{equation}
    Therefore, $Q^2 (\phi_{i+1}-\phi_{i}) \ge \zeta$ implies that $Q^2 (\beta_{i+1}-\beta_{i}) \ge (1+\beta_-^2)\zeta$.
    This means that
    \[
        \mathcal{F}^v(\phi_-, \phi_+, \zeta, Q) \le \mathcal{F}^s(\beta_-, \beta_+, (1+\beta_-^2)\zeta, Q).
    \]
    The lower bound for $\mathcal{F}^v$ follows similarly.
\end{proof}

Given a local star-shaped region $\mathcal{D}$, recall the radial function $r_{\mathcal D}$ from Definition~\ref{def:local-star-shaped-region} and the relation
\[
x_{\mathcal D}(\beta)
=\frac{r_{\mathcal D}(\arctan\beta)}{\sqrt{1+\beta^2}}
\]
for $0\le\beta\le1$.
The functions $x_{\mathcal D}$ and $r_{\mathcal D}$ describe the boundary of $\mathcal D$ in terms of slopes and angles, respectively (see Figure~\ref{fig:local-star-shaped-region}).
The following argument treats slopes and angles with a boundary approximation and gives the integral formulae for the limiting
slope and visual gap counts.

\begin{theorem}\label{main calculation}
Let $\mathcal{D}$ be a local star-shaped region. Suppose that $\widehat{\Lambda}$ has a uniform planar density and that the limiting slope gap count $F^s(0,\beta,\zeta)$ exists for all $(\beta,\zeta)\in[0,1]\times[0,\infty)$. Then the limiting slope and visual gap counts exist, are continuous on $(0,\infty)$,
and satisfy
\begin{align}
 F_{\mathcal{D}}^s(\zeta)
 &=\int_0^1x_{\mathcal{D}}(\beta)^2
       K(\beta,x_{\mathcal{D}}(\beta)^2\zeta)\,\dd\beta,\label{eq:regional-slope-count}\\
 F_{\mathcal{D}}^v(\zeta)
 &=\int_0^{\pi/4}r_{\mathcal{D}}(\phi)^2
       K(\tan\phi,r_{\mathcal{D}}(\phi)^2\zeta)\,\dd\phi\label{eq:regional-visual-count}
\end{align}
for all $\zeta\ge0$.
\end{theorem}
\begin{proof}
Choose a partition $\Delta=(0=\beta_0<\cdots<\beta_{n+1}=1)$, and let $\phi_k=\arctan\beta_k$.
Define
\[
 m_k=\min_{\beta_k\le\beta\le\beta_{k+1}}x_{\mathcal{D}}(\beta),
 \qquad
 M_k=\max_{\beta_k\le\beta\le\beta_{k+1}}x_{\mathcal{D}}(\beta).
\]
For $0<m\le M$, let
\[
 E_{\alpha,\beta,m,M,Q}
 =T_{\alpha,\beta,MQ}\setminus T_{\alpha,\beta,mQ}.
\]
Its area is $Q^2(M^2-m^2)(\beta-\alpha)/2$.
Thus, we have
\[
\begin{aligned}
 &\sum_{k=0}^n\mathrm{Area}(E_{\beta_k,\beta_{k+1},m_k,M_k,1})\\
 &=\frac12\sum_{k=0}^n(\beta_{k+1}-\beta_k)(M_k^2-m_k^2)\\
 &\le\frac12\max_k(M_k^2-m_k^2).
\end{aligned}
\]
Since $x_\mathcal{D}^2(\beta)$ is uniformly continuous on $[0,1]$, this area sum tends to zero as the maximal gap of the partition $\Delta$, namely 
\[
 \|\Delta\|:=\max_k(\beta_{k+1}-\beta_k),
\]
tends to zero.
Since $\widehat{\Lambda}$ has a uniform planar density, for each fixed partition $\Delta$, we have
\[
 \lim_{Q\to\infty}\frac1{Q^2}
 \sum_{k=0}^n
 \#(E_{\beta_k,\beta_{k+1},m_k,M_k,Q}\cap\widehat{\Lambda})
 =c(\widehat{\Lambda})\sum_{k=0}^n\mathrm{Area}(E_{\beta_k,\beta_{k+1},m_k,M_k,1}).
\]

Let $\mathcal{P}_k(\mathcal{D},Q)=\{(x,y)\in \widehat{\Lambda}\cap Q\mathcal{D}:\beta_k x\le y\le\beta_{k+1} x\}$ for $0\le k\le n$. We have
\[
\widehat{\Lambda}\cap T_{\beta_k,\beta_{k+1},m_kQ}
\subseteq \mathcal P_k(\mathcal D,Q)
\subseteq \widehat{\Lambda}\cap T_{\beta_k,\beta_{k+1},M_kQ}.
\]
Note that $\mathcal{F}^v_{T_{\beta_k,\beta_{k+1},m}}(\zeta,Q)=\mathcal{F}^v_{T_{\beta_k,\beta_{k+1},1}}(m^2\zeta,mQ)$ for any $m>0$.
Applying Lemma~\ref{gap count stability}, we obtain that
\begin{equation}\label{upper count}
\begin{aligned}
 \mathcal F_{\mathcal{D}}^v(\zeta,Q)
 &\le\sum_{k=0}^n
       \mathcal F^v(\phi_k,\phi_{k+1},m_k^2\zeta,m_kQ)\\
 &+\sum_{k=0}^n
       \#(E_{\beta_k,\beta_{k+1},m_k,M_k,Q}\cap\widehat{\Lambda})+n,
\end{aligned}
\end{equation}
\begin{equation}\label{lower count}
\begin{aligned}
 \mathcal F_{\mathcal{D}}^v(\zeta,Q)
 &\ge\sum_{k=0}^n
       \mathcal F^v(\phi_k,\phi_{k+1},M_k^2\zeta,M_kQ)\\
 &-\sum_{k=0}^n
       \#(E_{\beta_k,\beta_{k+1},m_k,M_k,Q}\cap\widehat{\Lambda})-n.
\end{aligned}
\end{equation}
Using the same argument, we get the corresponding slope gap count estimates. The formulae are obtained by replacing $\mathcal F^v(\phi_k,\phi_{k+1},\cdot,\cdot)$ with $\mathcal F^s(\beta_k,\beta_{k+1},\cdot,\cdot)$.

For the slope gap count, we divide the terms of the upper bound estimate by $Q^2$ and take upper limits. Then we have
\[
 \limsup_{Q\to\infty}Q^{-2}\mathcal F_{\mathcal{D}}^s(\zeta,Q)
 \le\sum_{k=0}^n m_k^2F^s(\beta_k,\beta_{k+1},m_k^2\zeta)
       +c(\widehat{\Lambda})\sum_{k=0}^n\mathrm{Area}(E_{\beta_k,\beta_{k+1},m_k,M_k,1}).
\]
By Proposition~\ref{prop:slope-kernel-properties}(4), we have for any $0\le k\le n$,
\[
    F^s(\beta_k,\beta_{k+1},m_k^2\zeta)=\int_{\beta_k}^{\beta_{k+1}}K(\beta,m_k^2\zeta)\,\dd \beta.
\]
Define the step function $m_\Delta(\beta)=\sum_{k=0}^{n}m_k \ind_{[\beta_k,\beta_{k+1})}(\beta)$ for all $\beta\in[0,1]$. We have
\[
    \sum_{k=0}^n m_k^2F^s(\beta_k,\beta_{k+1},m_k^2\zeta)
    =\sum_{k=0}^n m_k^2 \int_{\beta_k}^{\beta_{k+1}}K(\beta,m_k^2\zeta)\,\dd \beta
    =\int_0^1 m_\Delta(\beta)^2 K(\beta, m_\Delta(\beta)^2\zeta)\,\dd\beta.
\]
For a.e. $\beta\in[0,1]$, $m_\Delta(\beta)\to x_\mathcal{D}(\beta)$ as $\|\Delta\|\to 0$. By Proposition~\ref{prop:slope-kernel-properties}, for a.e. $\beta\in[0,1]$, $K(\beta,\zeta)$ is continuous in $\zeta\in(0,\infty)$. Thus, for every $\zeta>0$ and a.e. $\beta\in[0,1]$,
\[
    m_\Delta(\beta)^2 K(\beta, m_\Delta(\beta)^2\zeta)\to x_{\mathcal{D}}(\beta)^2K(\beta,x_{\mathcal{D}}(\beta)^2\zeta)
\]
as $\|\Delta\|\to 0$. For the case of $\zeta=0$, this convergence also holds by \eqref{eq:slope-kernel-zero}. Moreover, we have
\[
    |m_\Delta(\beta)^2 K(\beta, m_\Delta(\beta)^2\zeta)|\le \|x_\mathcal{D}\|_\infty^2 \frac{c(\widehat{\Lambda})}{2}
\]
for $\zeta\ge0$ and a.e. $\beta\in[0,1]$. Thus, by the dominated convergence theorem, as $\|\Delta\|\to 0$, the sums $\sum_{k=0}^n m_k^2F^s(\beta_k,\beta_{k+1},m_k^2\zeta)$ converge to
\[
 \int_0^1x_{\mathcal{D}}(\beta)^2K(\beta,x_{\mathcal{D}}(\beta)^2\zeta)\,\dd\beta.
\] Noting that the lower bound has the same limit by a similar argument, we obtain the formula of the limiting slope gap count.

For the visual gap count, we divide the terms of \eqref{upper count} by $Q^2$ and take upper limits. Combining this with Lemma~\ref{vs lem}, we get
\[
\begin{aligned}
     \limsup_{Q\to\infty}Q^{-2}\mathcal F_{\mathcal{D}}^v(\zeta,Q)
     &\le\lim_{Q\to\infty}Q^{-2}\sum_{k=0}^n\mathcal{F}^s(\beta_k,\beta_{k+1},m_k^2(1+\beta_k^2)\zeta,m_k Q)\\
     &+c(\widehat{\Lambda})\sum_{k=0}^n\mathrm{Area}(E_{\beta_k,\beta_{k+1},m_k,M_k,1})\\
     &=\sum_{k=0}^n m_k^2 F^s(\beta_k,\beta_{k+1},m_k^2(1+\beta_k^2)\zeta)\\
     &+c(\widehat{\Lambda})\sum_{k=0}^n\mathrm{Area}(E_{\beta_k,\beta_{k+1},m_k,M_k,1}).
\end{aligned}
\]
By Proposition~\ref{prop:slope-kernel-properties}(4), we have for any $0\le k\le n$,
\[
    F^s(\beta_k,\beta_{k+1},m_k^2(1+\beta_k^2)\zeta)=\int_{\beta_k}^{\beta_{k+1}}K(\beta,m_k^2(1+\beta_k^2)\zeta)\,\dd\beta.
\]
We define the step function $b_{\Delta,-}(\beta)=\sum_{k=0}^n \beta_k \ind_{[\beta_k,\beta_{k+1})}(\beta)$ for all $\beta\in[0,1]$, and use the same $m_\Delta(\beta)$ as in the slope case. Then we have
\[
    \sum_{k=0}^n m_k^2 F^s(\beta_k,\beta_{k+1},m_k^2(1+\beta_k^2)\zeta)
    =\int_0^1 m_\Delta(\beta)^2 K(\beta,m_\Delta(\beta)^2(1+b_{\Delta,-}(\beta)^2)\zeta)\,\dd\beta.
\]
As $\|\Delta\|\to 0$, $b_{\Delta,-}(\beta)\to \beta$ for a.e. $\beta\in[0,1]$. Applying the dominated convergence theorem as in
the slope case, we see that the sums converge to
\[
    \int_0^1x_{\mathcal{D}}(\beta)^2K(\beta,x_{\mathcal{D}}(\beta)^2(1+\beta^2)\zeta)\,\dd\beta=\int_0^{\pi/4}r_\mathcal{D}(\phi)^2K(\tan\phi,r_\mathcal{D}(\phi)^2\zeta)\,\dd\phi
\]
as $\|\Delta\|\to 0$. Here the equality follows from the substitution $\beta=\tan\phi$.
For the lower bound, we apply the same argument to \eqref{lower count} and get the same limit.
Thus, we obtain the formula of the limiting visual gap count.

Finally, by Proposition~\ref{prop:slope-kernel-properties}(3), for a.e. $\beta\in[0,1]$, the slope kernel $K(\beta,\zeta)$ is continuous in $\zeta\in(0,\infty)$. Then by boundedness of the integrands of \eqref{eq:regional-slope-count} and \eqref{eq:regional-visual-count} and the dominated convergence theorem, we obtain that both $F_\mathcal{D}^s(\zeta)$ and $F_\mathcal{D}^v(\zeta)$ are continuous in $\zeta\in(0,\infty)$.
\end{proof}

We now specialize the integral formulae to the triangle
$\mathcal{D}^s$ and the circular sector $\mathcal{D}^v$.

\begin{proposition}\label{Fv}
Suppose that $\widehat{\Lambda}$ has a uniform planar density and that the limiting slope gap count $F^s(0,\beta,\zeta)$ exists for all $(\beta,\zeta)\in[0,1]\times[0,\infty)$. Consider the triangle $\mathcal{D}^s$ and the circular sector $\mathcal{D}^v$.
Then we have for every $\zeta\ge0$,
\[
    F_{\mathcal{D}^s}^s(\zeta)=\int_0^1K(\beta,\zeta)\,\dd\beta,
\]
\[
    F_{\mathcal{D}^v}^v(\zeta)=\int_0^1K(\beta,\zeta)\,\frac{\dd\beta}{1+\beta^2}.
\]
In particular, if the slope kernel is direction-independent, we have
\[
    F_{\mathcal{D}^s}^s(\zeta)=K(\zeta),
\] 
\[ 
    F_{\mathcal{D}^v}^v(\zeta)=\frac{\pi}{4}K(\zeta).
\]
\end{proposition}
\begin{proof}
    In $\mathcal{D}^s$, $x_{\mathcal{D}^s}(\beta)\equiv1$. By Theorem~\ref{main calculation}, we have
    \[
        F_{\mathcal{D}^s}^s(\zeta)=\int_0^1K(\beta,\zeta)\,\dd\beta.
    \]
    In $\mathcal{D}^v$, $r_{\mathcal{D}^v}(\phi)\equiv1$. By Theorem~\ref{main calculation}, we have
    \[
        F_{\mathcal{D}^v}^v(\zeta)=\int_0^{\pi/4}K(\tan\phi,\zeta)\,\dd\phi
        =\int_0^1K(\beta,\zeta)\,\frac{\dd\beta}{1+\beta^2}.
    \]
    The last two formulae follow directly by replacing $K(\beta,\zeta)$ with $K(\zeta)$.
\end{proof}

\subsection{From limiting gap counts to gap distributions}
We now pass from the limiting gap counts to the corresponding
gap distributions using Lemma~\ref{counting to probability}.
\begin{theorem}\label{general gap formula}
Let $\mathcal{D}$ be a local star-shaped region. Suppose that $\widehat{\Lambda}$ has a uniform planar density $c(\widehat{\Lambda})$ and that the limiting slope gap count $F^s(0,\beta,\zeta)$ exists for all $(\beta,\zeta)\in[0,1]\times[0,\infty)$. Then the slope and visual gap distributions exist.
Their tail functions are
\begin{align}
 \mu^s_{\widehat{\Lambda},\mathcal{D}}([t,\infty))
 &=\frac1{c(\widehat{\Lambda})\mathrm{Area}(\mathcal{D})}\int_0^1x_{\mathcal{D}}(\beta)^2
       K\!\left(\beta,\frac{x_{\mathcal{D}}(\beta)^2t}{c(\widehat{\Lambda})\mathrm{Area}(\mathcal{D})}\right)\,\dd\beta,\label{eq:regional-slope-law}\\
 \mu^v_{\widehat{\Lambda},\mathcal{D}}([t,\infty))
 &=\frac1{c(\widehat{\Lambda})\mathrm{Area}(\mathcal{D})}\int_0^{\pi/4}r_{\mathcal{D}}(\phi)^2
       K\!\left(\tan\phi,\frac{\pi r_{\mathcal{D}}(\phi)^2t}{4c(\widehat{\Lambda})\mathrm{Area}(\mathcal{D})}\right)\,\dd\phi,
  \label{eq:regional-visual-law}
\end{align}
where $t\ge0$.
\end{theorem}
\begin{proof}
Uniform planar density gives $N(\mathcal{D},Q)/Q^2\to c(\widehat{\Lambda})\mathrm{Area}(\mathcal{D})$ as $Q\to\infty$.
Applying Lemma~\ref{counting to probability} with $L=1$ for slope gaps
and $L=\pi/4$ for visual gaps, we obtain the respective values of $\lambda$:
\[
 \lambda_{\mathcal{D}}^s=c(\widehat{\Lambda})\mathrm{Area}(\mathcal{D}),\qquad \lambda_{\mathcal{D}}^v=\frac{4c(\widehat{\Lambda})\mathrm{Area}(\mathcal{D})}{\pi}.
\]
Thus
\begin{align*}
 \mu^s_{\widehat{\Lambda},\mathcal{D}}([t,\infty))
 &=\frac{F_{\mathcal{D}}^s(t/\lambda_{\mathcal{D}}^s)}{c(\widehat{\Lambda})\mathrm{Area}(\mathcal{D})},\\
 \mu^v_{\widehat{\Lambda},\mathcal{D}}([t,\infty))
 &=\frac{F_{\mathcal{D}}^v(t/\lambda_{\mathcal{D}}^v)}{c(\widehat{\Lambda})\mathrm{Area}(\mathcal{D})}.
\end{align*}
By Theorem~\ref{main calculation} we get the result.
\end{proof}

When the slope kernel is direction-independent,
Proposition~\ref{Fv} shows that the limiting visual
gap count in $\mathcal{D}^v$ is $\pi/4$ times the
limiting slope gap count in $\mathcal{D}^s$.
This factor disappears after normalization, yielding
the following equality of gap distributions.
\begin{theorem}\label{thm:general-coincidence}
    Suppose that $\widehat{\Lambda}$ has a uniform planar density $c(\widehat{\Lambda})$ and that the limiting slope gap count $F^s(0,\beta,\zeta)$ exists for all $(\beta,\zeta)\in[0,1]\times[0,\infty)$. Suppose that the slope kernel is direction-independent. Consider the triangle $\mathcal{D}^s$ and the circular sector $\mathcal{D}^v$. Then we have
    \[
        \mu^s_{\widehat{\Lambda},\mathcal D^s}
        =\mu^v_{\widehat{\Lambda},\mathcal D^v}.
    \]
    Moreover, their common tail function is given by
    \begin{equation}\label{eq:general-common-tail}
        H(t)=\frac{2}{c(\widehat{\Lambda})}K\left(\frac{2t}{c(\widehat{\Lambda})}\right)
    \end{equation}
    for every $t\ge0$.
\end{theorem}
\begin{proof}
    Since $\mathrm{Area}(\mathcal{D}^s)=1/2$ and
    $\mathrm{Area}(\mathcal{D}^v)=\pi/8$, the respective values of $\lambda$ for Lemma~\ref{counting to probability} are
    \[
        \lambda_{\mathcal{D}^s}^s
        =\lambda_{\mathcal{D}^v}^v
        =\frac{c(\widehat{\Lambda})}{2}.
    \]
    By Proposition~\ref{Fv} and
    \eqref{eq:count-to-probability}, we obtain
    \[
        \mu^s_{\widehat{\Lambda},\mathcal{D}^s}([t,\infty))
        =\mu^v_{\widehat{\Lambda},\mathcal{D}^v}([t,\infty))
        =\frac{2}{c(\widehat{\Lambda})}
        K\left(\frac{2t}{c(\widehat{\Lambda})}\right)
    \]
    for every $t\ge0$.
\end{proof}

\section{Gap distributions on Veech surfaces}\label{sec:slope gap section}
In this section, we show that the visible holonomy vectors
of a Veech surface have uniform planar density and a
direction-independent slope kernel.
We also establish the invariance of the slope kernel under
the action of $\mathrm{SL}(2,\mathbb R)$.

\subsection{Holonomy vectors and uniform planar density}
Gluing the sides of finitely many polygons in parallel pairs of equal length and opposite boundary orientation by translations produces a translation surface, provided that the resulting space is connected.
The resulting surface inherits the complex structure and the one-form $\dd z$ from $\mathbb C$.
Both extend across the identified vertices: a vertex of total angle $2\pi(k+1)$ with $k\ge1$ is a cone point and a zero of order $k$, while a vertex of total angle $2\pi$ is a regular point.
Thus a translation surface is represented by a pair $(X,\omega)$, where $X$ is a compact connected Riemann surface of genus $g\ge1$ and $\omega$ is a nonzero holomorphic one-form.
For $g\ge2$, write $\Sigma$ for the zero set of $\omega$, which is also the set of cone points.
When $g=1$, the zero set is empty, and we instead let $\Sigma$ consist of the single marked point.
This point is regular for the flat metric, but is an allowed endpoint of saddle connections.
See \cite{massart2022short} for background and \cite{AC2014Poincare,osw2025effective} for the torus case.

The translation charts induce a flat metric away from the cone points.
A saddle connection is a geodesic segment of positive length whose endpoints lie in $\Sigma$ and whose interior avoids $\Sigma$.
The two endpoints may coincide.
The holonomy vector of an oriented saddle connection $\gamma$ is $\int_\gamma\omega\in\mathbb C\simeq\mathbb R^2$.
Write $\Lambda_\omega$ for the set of these vectors, taking both orientations of every saddle connection.
Let $\widehat{\Lambda}_\omega$ be the visible subset, obtained by retaining the shortest vector in each direction.

In genus one, identify the marked torus with $\mathbb R^2/\mathcal{L}$, where $\mathcal{L}$ is its period lattice and the marked point is the class of the origin.
If $u,v$ form a basis of $\mathcal{L}$, then
\[
 \Lambda_\omega=\widehat{\Lambda}_\omega
 =\{mu+nv:(m,n)\in\mathbb Z^2,\ \gcd(|m|,|n|)=1\}.
\]

Applying $g\in\mathrm{SL}(2,\mathbb R)$ to the polygons and retaining the side identifications defines the natural action on translation surfaces, with the marked point carried along in genus one.
This action has the equivariance property $g\widehat{\Lambda}_\omega=\widehat{\Lambda}_{g\omega}$.
Here we write $g\omega$ for the transformed surface $g(X,\omega)$.
Let $\Gamma=\mathrm{SL}(X,\omega)$ be the stabilizer of $(X,\omega)$ under this $\mathrm{SL}(2,\mathbb{R})$-action.
We call $\Gamma$ the Veech group of $(X,\omega)$.
A surface is called a \emph{Veech surface} if $\Gamma$ is a lattice in $\mathrm{SL}(2,\mathbb R)$.

Now suppose that $(X,\omega)$ is a Veech surface. Its set of holonomy vectors is a finite union of disjoint $\Gamma$-orbits \cite{uyanik2016distribution}, so we can write
\[
    \Lambda_\omega = \bigsqcup_{i=1}^{\ell} \Gamma u_i
\]
for some $\ell\in\mathbb N$, where $u_i\ne0$ are vectors in $\mathbb R^2$. In the marked-torus case, we have $\ell=1$.
Visibility is preserved by $\Gamma$, since $g(tp)=t\,g(p)$ for every $g\in\mathrm{SL}(2,\mathbb R)$ and $p\in\mathbb{R}^2$.
Thus the visible subset is a union of some of these orbits: there is $n\le\ell$ such that
\[
    \widehat{\Lambda}_\omega = \bigsqcup_{i=1}^n \Gamma v_i,
\]
where $\{v_i\}_{i=1}^n\subseteq\{u_i\}_{i=1}^\ell$.
These vectors lie in cusp directions and are fixed by the corresponding maximal unipotent subgroups (see \cite{uyanik2016distribution}).
We reduce density to the orbit theorem below.
Set $\Gamma^\pm=\langle\Gamma,-I\rangle$. If $-I\in\Gamma$, then $\Gamma^\pm=\Gamma$. If $-I\notin\Gamma$, then $\Gamma^\pm$ is a nonuniform lattice with $[\Gamma^\pm:\Gamma]=2$.
For $v\in\mathbb R^2\setminus\{0\}$,
\[
    \Gamma^\pm v =
        \begin{cases}
            \Gamma v &\text{if }\Gamma v \cap -\Gamma v \neq \emptyset,\\
            \Gamma v \sqcup -\Gamma v &\text{if }\Gamma v \cap -\Gamma v = \emptyset.
        \end{cases}
\]

Reversing oriented saddle connections shows that $\widehat{\Lambda}_\omega=-\widehat{\Lambda}_\omega$.
Hence its finitely many $\Gamma$-orbits can be regrouped into disjoint $\Gamma^\pm$-orbits when necessary.
Applying the following theorem to these orbits, without counting any orbit twice, gives the density of the entire visible set.

\begin{theorem}[See \cite{veech1998siegel}, Theorem 16.1]\label{thm:cite-veech}
    Let $\Gamma$ be a nonuniform lattice in $G = \mathrm{SL}(2, \mathbb{R})$, and assume $-I \in \Gamma$.
    Let $\Gamma_0$ be a maximal unipotent subgroup of $\Gamma$, and let $v \in \mathbb{R}^2 \setminus \{0\}$ be such that $\Gamma_0 v = v$.
    There exists a positive and finite constant $c(\Gamma, v)$ such that
    \begin{equation}\label{eq:lattice-orbit-density}
        \lim_{Q \to \infty} \frac{1}{Q^2} \sum_{w \in \Gamma v}\psi(\frac{w}{Q}) = c(\Gamma, v) \int_{\mathbb{R}^2} \psi(u)\dd u
    \end{equation}
    for any $\psi \in C_c(\mathbb{R}^2)$.
\end{theorem}

We now deduce uniform planar density in the sense of
Definition~\ref{def:uniform-planar-density}.
To pass from compactly supported continuous test functions to the indicator functions of bounded regions, we use the following lemma.
\begin{lemma}\label{lem:continuous-approximation}
    Suppose $\mathcal D$ is a bounded region with $\leb_{\mathbb{R}^2}(\partial \mathcal D)=0$. Then there exist an increasing sequence of functions $\{f_{n,-}\}_{n\ge1}$ and a decreasing sequence of functions $\{f_{n,+}\}_{n\ge1}$ in $C_c(\mathbb{R}^2)$ such that for every $n\ge 1$,
    \[
        f_{n,-}\le\ind_{\mathcal D}\le f_{n,+},
    \]
    and
    \[
        \int_{\mathbb{R}^2}(f_{n,+}(u)-f_{n,-}(u))\dd u\le \frac{1}{n}.
    \]
\end{lemma}
\begin{proof}
    For any $\delta>0$, let $U_{\delta,-}=\{p\in\mathcal D:\dist(p,\partial\mathcal D)\ge\delta\}$, and $U_{\delta,+}=\{p\in{\mathcal D}^c:\dist(p,\partial\mathcal D)\ge\delta\}^c$. Here $\dist$ means the Euclidean distance function in $\mathbb{R}^2$. Let $U_\delta=U_{\delta,+}\setminus U_{\delta,-}$. Since $\mathcal D$ is bounded, we have
    \[
        \lim_{\delta\to 0}\leb_{\mathbb{R}^2}(U_\delta)=\leb_{\mathbb{R}^2}(\partial \mathcal D)=0.
    \]
    For any $n>0$, there exists $\delta_n>0$ such that $\leb_{\mathbb{R}^2}(U_{\delta_n})\le 1/n$. We can let $\delta_n\downarrow 0$ as $n \to \infty$. Set
    \[
    f_{n,-}(p)=
        \begin{cases}
            1 & \text{if }p\in U_{\delta_n,-},\\
            \delta_n^{-1}\dist(p,\partial\mathcal D) & \text{if }p\in \mathcal{D}\setminus U_{\delta_n,-},\\
            0 & \text{if }p\in \mathcal{D}^c,
        \end{cases}
    \]
    and
    \[
    f_{n,+}(p)=
        \begin{cases}
            1 & \text{if }p\in \mathcal{D},\\
            1-\delta_n^{-1}\dist(p,\partial\mathcal D) &\text{if }p\in U_{\delta_n,+}\setminus \mathcal{D},\\
            0 & \text{if }p\in U_{\delta_n,+}^c.
        \end{cases}
    \]
    By construction, $f_{n,-},f_{n,+}\in C_c(\mathbb R^2)$. The sequence $\{f_{n,-}\}_{n\ge1}$ is increasing, and $\{f_{n,+}\}_{n\ge1}$ is decreasing. We have $f_{n,-}\le\ind_{\mathcal D}\le f_{n,+}$. Finally, we have
    \[
        \int_{\mathbb{R}^2}(f_{n,+}(u)-f_{n,-}(u))\dd u\le \leb_{\mathbb{R}^2}(U_{\delta_n})\le\frac{1}{n}.
    \]
\end{proof}

\begin{proposition}\label{density}
    For any Veech surface $(X, \omega)$, let $\widehat{\Lambda}_\omega$ be the set of visible holonomy vectors. 
    Then $\widehat{\Lambda}_\omega$ has a uniform planar density. More precisely, there exists a positive and finite constant $c(\omega)$ such that for any bounded region $\mathcal{D}$ with $\leb_{\mathbb{R}^2}(\partial \mathcal D)=0$,
    \begin{equation}\label{eq:visible-holonomy-density}
        \lim_{Q\to\infty}
        \frac{\#({\widehat{\Lambda}_\omega}\cap Q\mathcal{D})}{Q^2}
        =c(\omega)\mathrm{Area}(\mathcal{D}).
    \end{equation}
\end{proposition}
\begin{proof}
    Note that $\widehat{\Lambda}_\omega$ is a finite union of disjoint and discrete $\Gamma^\pm$-orbits. Summing up all the contributions from these orbits and applying Theorem~\ref{thm:cite-veech}, we obtain a positive and finite constant $c(\omega)$ such that
    \begin{equation}\label{eq:integral-density-formula}
        \lim_{Q\to\infty}\frac{1}{Q^2}\sum_{v\in\widehat{\Lambda}_\omega}\psi(\frac{v}{Q})=c(\omega)\int_{\mathbb{R}^2}\psi(u)\dd u
    \end{equation}
    for any $\psi\in C_c(\mathbb{R}^2)$. Applying Lemma~\ref{lem:continuous-approximation} to the indicator function $\ind_\mathcal{D}$, we obtain the sequences $\{f_{n,-}\}_{n\ge1}$ and $\{f_{n,+}\}_{n\ge1}$ in $C_c(\mathbb{R}^2)$. By \eqref{eq:integral-density-formula}, we have for any $n\ge1$,
    \[
        \lim_{Q\to\infty}\frac{1}{Q^2}\sum_{v\in\widehat{\Lambda}_\omega}f_{n,-}(\frac{v}{Q})=c(\omega)\int_{\mathbb{R}^2}f_{n,-}(u)\dd u
    \]
    and
    \[
        \lim_{Q\to\infty}\frac{1}{Q^2}\sum_{v\in\widehat{\Lambda}_\omega}f_{n,+}(\frac{v}{Q})=c(\omega)\int_{\mathbb{R}^2}f_{n,+}(u)\dd u.
    \]
    Since $f_{n,-}\le\ind_{\mathcal D}\le f_{n,+}$, we have
    \[
        c(\omega)\int_{\mathbb{R}^2}f_{n,-}(u)\dd u
        \le\liminf_{Q\to\infty}\frac{\#({\widehat{\Lambda}_\omega}\cap Q\mathcal{D})}{Q^2}
        \le\limsup_{Q\to\infty}\frac{\#({\widehat{\Lambda}_\omega}\cap Q\mathcal{D})}{Q^2}
        \le c(\omega)\int_{\mathbb{R}^2}f_{n,+}(u)\dd u.
    \]
    Noting that
    \[
        \int_{\mathbb{R}^2}(f_{n,+}(u)-f_{n,-}(u))\dd u\le \frac{1}{n},
    \]
    we have
    \[
        \lim_{Q\to\infty}\frac{\#({\widehat{\Lambda}_\omega}\cap Q\mathcal{D})}{Q^2}
        =c(\omega)\int_{\mathbb{R}^2}\ind_{\mathcal{D}}(u)\dd u
        =c(\omega)\mathrm{Area}(\mathcal{D}).
    \]
\end{proof}
The uniform planar density $c(\omega)$ is the Siegel--Veech constant associated with counting visible holonomy vectors.

\subsection{The horocycle section and return times}
Fix a Veech surface $(X,\omega)$.
We express the slope gaps of $\widehat{\Lambda}_\omega$ in $T_{\alpha,\beta,1}$ as return times of the horocycle flow.

Let $G=\mathrm{SL}(2,\mathbb R)$, $\Gamma=\mathrm{SL}(X,\omega)$, and
\[
    g_t = \begin{bmatrix}
        e^{\frac{t}{2}} & 0\\
        0 & e^{-\frac{t}{2}}
    \end{bmatrix}
\] and
\[
    h_r = \begin{bmatrix}
        1 & 0\\
        -r & 1
    \end{bmatrix}.
\] They are the geodesic flow and the horocycle flow on the space $G/\Gamma$, respectively. Consider
\begin{equation}\label{eq:horocycle-section}
    \Omega_\omega = \{x\Gamma \in G/\Gamma: x\Lambda_\omega \cap ((0,1]\times\{0\}) \neq \emptyset \}.
\end{equation}
For almost every point in $G/\Gamma$ with respect to the Haar measure, the horocycle flow intersects this transversal at an unbounded discrete set of positive times.
Therefore, this is a Poincar\'e section for the horocycle flow on $G/\Gamma$ \cite{AC2014Poincare,kumanduri2024slope}.
Note that replacing $\Lambda_\omega$ by $\widehat{\Lambda}_\omega$ in \eqref{eq:horocycle-section} leaves the section unchanged.
Write $\mathcal{T}:\Omega_\omega\to\Omega_\omega$ for the first return map and $\mathcal{R}:\Omega_\omega\to(0,\infty)$ for its return time.
For $Y=g\Gamma$, write $\widehat{\Lambda}_Y=g\widehat{\Lambda}_\omega$.
Since $h_r(x,y)=(x,y-rx)$, a vector with $0<x\le1$ and $y>0$ becomes horizontal at time $r=y/x$.
Thus
\begin{equation}\label{sp:return}
 \mathcal{R}(Y)=\min\left\{\frac yx:(x,y)\in\widehat{\Lambda}_Y,\ 0<x\le1,\ y>0\right\}.
\end{equation}
For finite return time this minimum is attained, since the vectors below any fixed positive slope bound form a finite set.

Following \cite[Sections~2.2 and~3.2]{kumanduri2024slope}, we parametrize each coordinate chart of $\Omega_\omega$ by $Y=M_{a,b}Y_0$, where
\begin{equation}\label{eq:section-coordinates}
M_{a,b}=
\begin{pmatrix}
a&b\\
0&a^{-1}
\end{pmatrix},
\qquad 0<a\le1.
\end{equation}
Here $Y_0=C(X,\omega)$ for some $C\in G$.
We choose $C$ so that the shortest positive horizontal holonomy vector of $Y_0$ is $(1,0)$.
The shortest positive horizontal holonomy vector of $Y$ is then $(a,0)$, so $Y$ belongs to the section.
A holonomy vector $v=(x,y)\in\widehat{\Lambda}_{Y_0}$ then maps to $(ax+by,a^{-1}y)\in\widehat{\Lambda}_{Y}$.
We call $v$ a \emph{candidate} at $(a,b)$ if $y>0$ and $0<ax+by\le1$.
A candidate $v$ is a \emph{winner}, or \emph{winning vector}, if the
slope of $M_{a,b}v$ is minimal among all candidates at $(a,b)$.
A \emph{winning polygon} for $v$ is a polygonal region on which $v$ is a winner. Thus, $v$ determines $\mathcal{R}$ on this winning polygon.

Given $Q >0$ and $0 \le \alpha < \beta \le 1$, denote $\widehat{\Lambda}_\omega \cap T_{\alpha, \beta, Q}=\{p_i(Q)\}_{i=1}^{N(Q)}$ in increasing order of slope, where $N(Q)=\#(\widehat{\Lambda}_\omega\cap T_{\alpha,\beta,Q})$.
We use $p_i=p_i(Q)$ when there is no ambiguity.
For any $p_i$ with $1 \le i \le N(Q)$ and $r \ge 0$, we have
\[
    s(h_r(p_i))=s(p_i)-r.
\]
Consider the parametrized horocycle segment $H(Q):r\mapsto g_{-2 \log Q}h_r\Gamma$, $\alpha\le r\le\beta$.
Since
\[
    g_{-t}h_r g_t=h_{re^t}
\]
for all $r,t\in\mathbb R$, its length in horocycle time is $Q^2(\beta-\alpha)$.
The section is visited at the times $Q^2s(p_i(Q))$, $1\le i\le N(Q)$, along the orbit of $g_{-2\log Q}\Gamma$.
These visits are counted with their time multiplicities: different visit times may represent the same point when the horocycle is periodic.
For all sufficiently large $Q$, density gives $N(Q)\ge2$.
Starting at
\[
 x_Q=g_{-2\log Q}h_{s(p_1(Q))}\Gamma,
\]
the successive visits are $\mathcal{T}^{i-1}x_Q=h_{Q^2s(p_i(Q))}g_{-2\log Q}\Gamma$, $1\le i\le N(Q)$.
Thus
\begin{equation}\label{eq:slope-gap-return-count}
    \begin{aligned}
        \mathcal{F}^s(\alpha, \beta, \zeta, Q)
        &= \#\{1 \le i \le N(Q)-1: Q^2(s(p_{i+1})-s(p_{i}))\ge \zeta\}\\
        &= \#\{1\le i \le N(Q)-1: \mathcal{R}(\mathcal{T}^{i-1}x_Q)\ge \zeta\}\\
        &= \langle \sum_{i=1}^{N(Q)-1}\delta_{\mathcal{T}^{i-1}x_Q}, \ind_{\{\mathcal{R}\ge \zeta\}}\rangle.
    \end{aligned}
\end{equation}

Consider the suspension space $\Omega_\omega^{\mathcal{R}} := \{(x, r):x\in\Omega_\omega,\ 0\le r\le \mathcal{R}(x)\}/{\sim}$, where $(x,\mathcal{R}(x))\sim(\mathcal{T}x,0)$.
We use representatives with $0\le r<\mathcal{R}(x)$.
The map
\[
    \Phi: \Omega_\omega^{\mathcal{R}} \to G/\Gamma
\]
\[
    (x, r)\mapsto h_rx
\]
identifies the suspension with a subset of full Haar measure of $G/\Gamma$.
Write $\mu$ for Haar probability measure.
By \cite{kumanduri2024slope}, the section admits finitely many triangle-like coordinate regions, with overlapping edges assigned by a fixed convention.
Each region is of the form $M_{a,b}C\Gamma$ with $C\in G$ and the shortest positive horizontal vector in $\widehat{\Lambda}_{C\omega}$ is $(1,0)$.
By normalization, we use coordinate representatives with $0<a\le1$.
A chart with $a<0$ can be rewritten using $(a,b,C)\mapsto(-a,-b,-C)$, which leaves the product $M_{a,b}C$ unchanged.
This change is made separately in each chart, retaining all additional chart regions when $-I\notin\Gamma$.
Haar measure is locally proportional to $\dd a\dd b\dd r$.
Let $\nu$ be coordinate Lebesgue measure on the section, obtained by summing $\dd a\dd b$ over all disjoint coordinate regions and dividing by their total coordinate area.
For a constant $\kappa>0$, initially undetermined, we therefore have
\begin{equation}\label{haar}
    \dd\mu=\kappa\,\dd\nu\,\dd r,\qquad 0\le r<\mathcal{R}(x).
\end{equation}
On each coordinate region the return time has a positive lower bound, by \cite[Proposition~2.9]{osw2025effective}.
Since there are only finitely many regions, we can obtain $r_0>0$ such that $\mathcal{R}(x)> r_0$ on the section.
We will give a more precise description of the lower bound of $\mathcal{R}$ in Section~\ref{property section}.

Define the time-parametrized length measure $\sigma_{z,L}$ by
\[
 \int f\,\dd\sigma_{z,L}=\int_0^L f(h_rz)\,\dd r.
\]
This definition counts repeated traversals of periodic orbits.
Let $D_Q=Q^2(s(p_{N(Q)}(Q))-s(p_1(Q)))$.
The complete return time intervals give
\[
 \int f\,\dd\sigma_{x_Q,D_Q}
 =\sum_{i=0}^{N(Q)-2}\int_0^{\mathcal{R}(\mathcal{T}^ix_Q)}f(h_r\mathcal{T}^ix_Q)\,\dd r.
\]
Let
\[
    \nu_Q=\dfrac{1}{N(Q)-1}\sum_{i=1}^{N(Q)-1} \delta_{\mathcal{T}^{i-1}x_Q},
\]
and
\[
    \nu_Q^{\mathcal{R}} = \dfrac{1}{D_Q}\sigma_{x_Q,D_Q}.
\]
In suspension coordinates,
\begin{equation}\label{measure rel}
    \dd\nu_Q^{\mathcal{R}}=\dfrac{N(Q)-1}{D_Q}\dd\nu_Q\,\dd r,\qquad 0\le r<\mathcal{R}(x).
\end{equation}

The proof below uses the same idea of thickening the section along the horocycle flow as in \cite{osw2025effective}.
They use truncation and smoothing to obtain effective estimates.
Here we only need weak convergence on the section, which we obtain from equidistribution of expanding horocycle segments by applying the Portmanteau theorem to flow boxes whose boundaries have zero measure.
\begin{theorem}\label{T ergodic}
    As $Q\to\infty$, we have $\nu_Q\Rightarrow\nu$.
    Moreover, $\kappa=c(\omega)/2$ in~\eqref{haar}.
\end{theorem}
\begin{proof}
Let $L_Q=Q^2(\beta-\alpha)$.
Applying Proposition~\ref{density} to the region $T_{\alpha,\beta, 1}$, we obtain that
\[
 \frac{N(Q)}{Q^2}\to\frac{c(\omega)}2(\beta-\alpha).
\]
Applying Proposition~\ref{density} to the same type of triangles with slopes corresponding to arbitrary subintervals of $[\alpha,\beta]$, we see that the slopes of the visible holonomy vectors are dense in $[\alpha,\beta]$.
In particular, we have
\[
 s(p_1(Q))\to\alpha,
 \qquad s(p_{N(Q)}(Q))\to\beta.
\]
The normalized length measures on the expanding horocycle segments $H(Q)$ converge to $\mu$, by \cite[Theorem~4.1]{osw2025effective}.
By uniform approximation, we can extend the test functions from $C_c^\infty(G/\Gamma)$ to $C_c(G/\Gamma)$.
Since $\mu$ is a probability measure, no mass escapes to infinity, giving weak convergence of probability measures.
Consider an arbitrary test function $f\in C_b(G/\Gamma)$.
Since
\[
 |\frac{1}{D_Q}\int f\,\dd\sigma_{x_Q,D_Q}-\frac{1}{L_Q}\int f\, \dd\sigma_{g_{-2\log Q}h_\alpha\Gamma,L_Q}|\le 2\|f\|_\infty\frac{L_Q-D_Q}{L_Q}=o(1)
\]
as $Q\to\infty$,
we obtain that
\begin{equation}\label{horo equidistribute}
 \nu_Q^{\mathcal{R}}\Rightarrow\mu,
 \qquad \frac{N(Q)-1}{D_Q}\to\frac{c(\omega)}2.
\end{equation}

Recall that we can choose a number $r_0>0$ satisfying $r_0<\mathcal{R}(x)$ on the section $\Omega_\omega$. Then fix $0<\varepsilon<r_0$. Choose any Borel $\nu$-continuity set $A\subseteq\Omega_\omega$. This means that $\nu(\partial A)=0$, where $\partial A$ is the boundary of $A$ in $\Omega_\omega$. We consider the flow box
\[
 B_\varepsilon(A)=\{h_rx:x\in A, 0\le r\le \varepsilon\}.
\]
The parametrization $(x,r)\mapsto h_rx$ of the flow box is injective. Apart from possible accumulation points arising from the cusp ends, the boundary of $B_\varepsilon(A)$ is contained in the images of $\partial A\times[0,\varepsilon]$, $A\times\{0,\varepsilon\}$, and the images of edges of finitely many coordinate charts of the section $\Omega_\omega$ under the flow $h_r$ for $0\le r\le\varepsilon$. All these parts have $\mu$-measure zero by $\nu(\partial A)=0$ and the local product formula \eqref{haar}.

It remains to consider possible accumulation points arising from the cusp ends. More precisely, we need to consider the image of cusp parts of $A$ under the flow $h_r$. At a cusp part of $A$, consider the parametrization of the form $M_{a,b}C\Gamma$ as mentioned above. We have $a\to 0$ and the horizontal holonomy vector $(a,0)$ is mapped to $(a,-ra)$ by $h_r$. Thus, after applying $h_r$ with $0\le r\le \varepsilon$, the length of the shortest holonomy vector is at most $a\sqrt{1+\varepsilon^2}$, and it tends uniformly to zero. By Masur's compactness criterion, the image of cusp ends under the flow $h_r$ escapes every compact subset of $G/\Gamma$ and cannot contribute to the boundary of $B_\varepsilon(A)$. Thus, $B_\varepsilon(A)$ is a $\mu$-continuity set. 

By~\eqref{haar} and~\eqref{measure rel},
\[
 \mu(B_\varepsilon(A))=\kappa\varepsilon\nu(A),
 \qquad
 \nu_Q^{\mathcal{R}}(B_\varepsilon(A))=\varepsilon\frac{N(Q)-1}{D_Q}\nu_Q(A).
\]
Here the second identity integrates over the $N(Q)-1$ complete return time intervals. It allows multiplicities over the section $\Omega_\omega$. 
Taking $A=\Omega_\omega$ and applying~\eqref{horo equidistribute} and the Portmanteau theorem gives $\kappa=c(\omega)/2$.
Applying the same identities to an arbitrary such $A$ yields $\nu_Q(A)\to\nu(A)$ as $Q\to\infty$.
Since this holds for every $\nu$-continuity set $A$, we conclude that
$\nu_Q\Rightarrow\nu$.
\end{proof}

\subsection{Direction-independence of the slope kernel}
\begin{proposition}\label{Fs}
    Let $(X,\omega)$ be a Veech surface and consider the point set $\widehat{\Lambda}=\widehat{\Lambda}_\omega$.
    For any $0 \le \alpha < \beta \le 1$ and $\zeta \ge 0$, the limit
    \[
        F^s(\alpha, \beta, \zeta) = \lim_{Q \to \infty} \frac{1}{Q^2}\mathcal{F}^s(\alpha, \beta, \zeta, Q)
    \]
    exists.
    Moreover,
    \begin{equation}\label{eq:direction-independent-slope-kernel}
        F^s(\alpha, \beta, \zeta) = (\beta - \alpha) F^s(0, 1, \zeta),
    \end{equation}
    and $F^s(0,1,\zeta)$ is a nonincreasing continuous function of $\zeta$.
\end{proposition}
\begin{proof}
On each of the finitely many polygonal pieces in a chart $M_{a,b}C\Gamma$, with $0<a\le1$, the return time has the form
\[
 \mathcal{R}(M_{a,b}C\Gamma)=\frac{y}{a(ax+by)},
\]
where $(x,y)\in\Lambda_{C\omega}$ is the holonomy vector of a fixed saddle connection of $C(X,\omega)$, with $y>0$ (see \cite{uyanik2016distribution,kumanduri2024slope}).
For $\zeta>0$, the level set $\mathcal{R}=\zeta$ lies on the smooth curve $b=(\zeta a)^{-1}-xa/y$, and $\mathcal{R}=0$ is impossible.
Thus every level set has $\nu$-measure zero.
Since $\mathcal{R}$ is continuous on each piece and the piece boundaries are also $\nu$-null, $\{\mathcal{R}\ge \zeta\}$ is a $\nu$-continuity set for every $\zeta\ge0$.

Applying Theorem~\ref{T ergodic} to~\eqref{eq:slope-gap-return-count}, we have
\[
    \lim_{Q \to \infty}\dfrac{\mathcal{F}^s(\alpha, \beta, \zeta, Q)}{N(Q)-1}
    =\lim_{Q \to \infty}\langle\nu_Q, \ind_{\{\mathcal{R}\ge \zeta\}}\rangle
    =\nu\{x: \mathcal{R}(x)\ge \zeta\}.
\]
By Proposition~\ref{density}, we have
\[
    \lim_{Q \to \infty}\dfrac{N(Q)-1}{Q^2(\beta-\alpha)}=\frac{c(\omega)}{2}.
\]
Therefore,
\begin{equation}\label{eq:slope-kernel-return-law}
    F^s(\alpha, \beta, \zeta)
    = \dfrac{(\beta - \alpha)c(\omega)}{2}\nu\{x: \mathcal{R}(x)\ge \zeta\}
    = (\beta - \alpha) F^s(0, 1, \zeta).
\end{equation}
The zero measure of all return-time level sets proves continuity in $\zeta$. Monotonicity follows directly from the counting definition.
\end{proof}
Differentiating with respect to the upper slope endpoint gives the following consequence.
\begin{corollary}\label{s identity}
    For any $0\le\beta\le1$ and $\zeta\ge0$, we have
    \[
        \dfrac{\partial F^s}{\partial \beta}(0, \beta, \zeta) = F^s(0, 1, \zeta).
    \]
    At $\beta=0$ and $1$, the derivatives are one-sided, with $F^s(0,0,\zeta)=0$.
    In particular, $\dfrac{\partial F^s}{\partial \beta}(0,\beta,\zeta)$ is continuous in $(\beta,\zeta)$.
\end{corollary}

The preceding corollary shows that the slope kernel of
$\widehat{\Lambda}_\omega$ is direction-independent.
We denote it by $K_\omega$ and write
\begin{equation}\label{eq:slope-kernel-definition}
    K_\omega(\zeta)
    :=K(\beta,\zeta)
    =\frac{\partial F^s}{\partial\beta}(0,\beta,\zeta)
    =F^s(0,1,\zeta)
\end{equation}
for every $\beta\in[0,1]$ and $\zeta\ge0$.
Thus $K_\omega$ is continuous and nonincreasing, and
$K_\omega(0)=c(\omega)/2$.

\subsection{Orbit invariance of the slope kernel}
\begin{lemma}\label{lem:slope-kernel-invariance}
Let $(X,\omega)$ be a Veech surface.
For every $g\in\mathrm{SL}(2,\mathbb R)$ and $\zeta\ge 0$, we have
\begin{equation}
 c(g\omega)=c(\omega),\qquad K_{g\omega}(\zeta)=K_\omega(\zeta).
\end{equation}
\end{lemma}
\begin{proof}
Let $G=\mathrm{SL}(2, \mathbb{R})$ and $\Gamma = \mathrm{SL}(X, \omega)$.
Then $\mathrm{SL}(gX, g\omega)=g\Gamma g^{-1}$.
There is a natural isomorphism
\[
    \Psi: G/(g\Gamma g^{-1}) \to G/\Gamma
\]
\[
    x(g\Gamma g^{-1}) \mapsto (xg)\Gamma.
\]
By definition, $\Omega_\omega=\{x\Gamma\in G/\Gamma:x\Lambda_\omega\cap((0,1]\times\{0\})\ne\varnothing\}$ and $\Omega_{g\omega}=\{x(g\Gamma g^{-1})\in G/(g\Gamma g^{-1}):x\Lambda_{g\omega}\cap((0,1]\times\{0\})\ne\varnothing\}$.
Since
\[
    xg\Lambda_\omega = \Lambda_{xg\omega} = x\Lambda_{g\omega},
\]
$x(g\Gamma g^{-1})\in\Omega_{g\omega}$ is equivalent to $\Psi(x(g\Gamma g^{-1}))=xg\Gamma\in\Omega_\omega$.
The map $\Psi$ is $G$-equivariant, so it intertwines the horocycle flows and maps one section onto the other.
It also carries Haar probability measure to Haar probability measure.
Disintegrating in the same horocycle time coordinate therefore identifies the induced transverse measures and their normalizations.
We indicate the dependence of the first return time and the normalized section measure on the surface by subscripts.
Then for the first return functions and normalized section measures, we have $\nu_\omega=\Psi_*\nu_{g\omega}$ and $\mathcal{R}_{g\omega}=\mathcal{R}_\omega\circ\Psi$.
Thus, for $\zeta\ge0$ and $g\in \mathrm{SL}(2,\mathbb{R})$,
\[
    \nu_{g\omega}\{x: \mathcal{R}_{g\omega}(x)\ge \zeta\}=\nu_{\omega}\{x: \mathcal{R}_{\omega}(x)\ge \zeta\}.
\]
Note that $\widehat{\Lambda}_{g\omega}=g\widehat{\Lambda}_\omega$ and $\det g=1$. By Proposition~\ref{density}, we have $c(g\omega)=c(\omega)$. Then by \eqref{eq:slope-kernel-return-law}, we obtain that
\[
    K_{\omega}(\zeta)
    =\dfrac{c(\omega)}{2}\nu_{\omega}\{x: \mathcal{R}_{\omega}(x)\ge \zeta\}
    =\dfrac{c(g\omega)}{2}\nu_{g\omega}\{x: \mathcal{R}_{g\omega}(x)\ge \zeta\}
    =K_{g\omega}(\zeta).
\]
\end{proof}

By the $\mathrm{SL}(2,\mathbb{R})$-invariance of the slope kernel, we obtain the invariance for gap distributions with a fixed local star-shaped region.
\begin{theorem}\label{affine invariant}
    For any local star-shaped region $\mathcal{D}$, the slope and visual gap distributions of a Veech surface are invariant under $\mathrm{SL}(2,\mathbb R)$ with $\mathcal{D}$ fixed.
    Explicitly, for every Veech surface $(X,\omega)$ and $g\in\mathrm{SL}(2,\mathbb R)$,
    \begin{equation}\label{eq:fixed-region-slope-invariance}
        \mu^s_{\widehat{\Lambda}_{g\omega}, \mathcal{D}}=\mu^s_{\widehat{\Lambda}_\omega, \mathcal{D}},
    \end{equation}
    and
    \begin{equation}\label{eq:fixed-region-visual-invariance}
        \mu^v_{\widehat{\Lambda}_{g\omega}, \mathcal{D}}=\mu^v_{\widehat{\Lambda}_\omega, \mathcal{D}}.
    \end{equation}
\end{theorem}
\begin{proof}
Lemma~\ref{lem:slope-kernel-invariance} gives $c(g\omega)=c(\omega)$ and $K_{g\omega}=K_\omega$.
Substituting these identities into Theorem~\ref{general gap formula} proves both equalities.
\end{proof}

\section{Visual gap distributions in star-shaped regions}\label{sec:full-visual-law}
\subsection{The integral formula for visual gap distributions}
Let $\Lambda$ be a closed and discrete subset of $\mathbb{R}^2$ with $0\notin\Lambda$.
Let $\mathcal D$ be a star-shaped region. We order the points of $\widehat{\Lambda}\cap Q\mathcal{D}$ by their arguments and write
\[
 0\le\vartheta_1(Q)<\cdots<\vartheta_{N(Q)}(Q)<2\pi,
 \qquad N(Q)=\#(\widehat{\Lambda}\cap Q\mathcal{D}).
\]
If $N(Q)\ge1$, we set $\vartheta_{N(Q)+1}(Q)=\vartheta_1(Q)+2\pi$.
The cyclic gaps $d_i(Q)=\vartheta_{i+1}(Q)-\vartheta_i(Q)$ with $1\le i\le N(Q)$ are positive and sum to $2\pi$.
Their empirical probability measure is
\[
 \mu^v_{\widehat{\Lambda},\mathcal{D},Q}
 =\frac1{N(Q)}\sum_{i=1}^{N(Q)}\delta_{N(Q)d_i(Q)/(2\pi)}.
\]

In this section, let
\[
\mathcal F_{\widehat{\Lambda},\mathcal{D}}^v(\zeta,Q)=\#\{1\le i\le N(Q):Q^2d_i(Q)\ge\zeta\}
\]
be the visual gap count with respect to all cyclic gaps. Let
\[
F_{\widehat{\Lambda},\mathcal{D}}^v(\zeta)=\lim_{Q\to\infty}Q^{-2}\mathcal F_{\widehat{\Lambda},\mathcal{D}}^v(\zeta,Q)
\]
be the limiting visual gap count, when the limit exists. If we consider a region contained in $\{(x,y)\in\mathbb{R}^2:0\le y\le x\}$, we count noncyclic gaps as in Section~\ref{sec:definitions}.

\begin{proof}[Proof of Theorem~\ref{whole region visual gap}]
The visual gap distribution $\mu_{\widehat{\Lambda}_\omega,\mathcal{D}}^v$ belongs to the circle case with $L=2\pi$ as in Section~\ref{sec:introduction}. We can partition this circle into eight intervals $I_k=[k\pi/4,(k+1)\pi/4)$ with $0\le k\le7$. Let
\[
\mathcal{D}_k=\mathcal{D}\cap\{r(\cos\phi,\sin\phi):\phi\in I_k, r\ge 0\},
\]
and let $\overline{\mathcal{D}}_k$ be the closure of $\mathcal{D}_k$. The rotation $g_k:z\mapsto e^{-k\pi\mathrm{i}/4}z$ maps $\overline{\mathcal{D}}_k$ to a local star-shaped region. The rotation preserves the visual gaps in each part and satisfies $g_k\widehat{\Lambda}_\omega=\widehat{\Lambda}_{g_k\omega}$.

We can deal with the visual gap count on the interval $[0,2\pi]$ instead of the circle of length $2\pi$. If $\vartheta_1(Q)>0$, we consider $0<\vartheta_1(Q)<\cdots<\vartheta_{N(Q)}(Q)<2\pi$. If $\vartheta_1(Q)=0$, we consider $0=\vartheta_1(Q)<\cdots<\vartheta_{N(Q)}(Q)<\vartheta_{N(Q)+1}(Q)=2\pi$. Then we lose at most 1 count compared to the circle case. Applying Lemma~\ref{gap count stability}(2) with $n=7$, we get
\begin{equation}\label{1/8 counting}
 \left|\mathcal F^v_{\widehat{\Lambda}_\omega,\mathcal{D}}(\zeta,Q)
 -\sum_{k=0}^7
 \mathcal F^v_{\widehat{\Lambda}_{g_k\omega},\,g_k\overline{\mathcal{D}}_k}(\zeta,Q)
 \right|\le8.
\end{equation}
By Theorem~\ref{main calculation}, Corollary~\ref{s identity},
and Lemma~\ref{lem:slope-kernel-invariance}, we obtain
\[
\begin{aligned}
    &\quad\lim_{Q\to\infty}\frac1{Q^2}
    \mathcal F^v_{\widehat{\Lambda}_{g_k\omega},\,g_k\overline{\mathcal{D}}_k}(\zeta,Q)\\
    &=\int_{0}^{\pi/4}
       r_{g_k\mathcal{D}}(\phi)^2K_{g_k\omega}(r_{g_k\mathcal{D}}(\phi)^2\zeta)\,\dd\phi\\
    &=\int_{k\pi/4}^{(k+1)\pi/4}
       r_{\mathcal{D}}(\phi)^2K_\omega(r_{\mathcal{D}}(\phi)^2\zeta)\,\dd\phi.
\end{aligned}
\]
Summing the eight parts and using~\eqref{1/8 counting}, we get the continuous limiting visual gap count
\begin{equation}\label{eq:full-visual-count}
 F^v_{\widehat{\Lambda}_\omega,\mathcal{D}}(\zeta)
 =\lim_{Q\to\infty}\frac{\mathcal F^v_{\widehat{\Lambda}_\omega,\mathcal{D}}(\zeta,Q)}{Q^2}
 =\int_0^{2\pi}r_{\mathcal{D}}(\phi)^2
             K_\omega(r_{\mathcal{D}}(\phi)^2\zeta)\,\dd\phi.
\end{equation}
By Proposition~\ref{density}, we have $N(Q)/Q^2\to c(\omega)\mathrm{Area}(\mathcal{D})$ as $Q\to\infty$.
Apply Lemma~\ref{counting to probability} with $m(Q)=N(Q)$, $L=2\pi$, and $C=c(\omega)\mathrm{Area}(\mathcal{D})$.
Thus, the limiting probability measure exists, and
\begin{equation}\label{eq:original-visual-gap-formula}
 \mu^v_{\widehat{\Lambda}_\omega,\mathcal{D}}([t,\infty))
 =\frac1{c(\omega)\mathrm{Area}(\mathcal{D})}
       F_{\widehat{\Lambda}_\omega,\mathcal{D}}^v\!\left(\frac{2\pi t}{c(\omega)\mathrm{Area}(\mathcal{D})}\right).    
\end{equation}
Taking $\mathcal D=B$ and applying
\eqref{eq:full-visual-count} to
\eqref{eq:original-visual-gap-formula}, we obtain
\begin{equation}\label{canonical survival}
    H_\omega(t)
    =\mu^v_{\widehat{\Lambda}_\omega,B}([t,\infty))
    =\frac{2}{c(\omega)}
    K_\omega\!\left(\frac{2t}{c(\omega)}\right).
\end{equation}
Finally, substituting \eqref{canonical survival} and
\eqref{eq:full-visual-count} into
\eqref{eq:original-visual-gap-formula} and applying
$\rho_\mathcal{D}(\phi)=\pi r_\mathcal{D}(\phi)^2/\mathrm{Area}(\mathcal{D})$, we obtain \eqref{eq:full-visual-law}.
\end{proof}

\subsection{The canonical distribution}\label{sec:canonical-law}
In this subsection, we prove Theorems~\ref{coincide theorem}
and~\ref{thm:visual-invariance}.
In the notation of Section~\ref{sec:definitions}, the slope gap distribution $\mu^s_{(X,\omega)}$ and the visual gap distribution $\mu^v_{(X,\omega)}$
defined in Section~\ref{sec:introduction} are given by
\[
 \mu^s_{(X,\omega)}
 =\mu^s_{\widehat{\Lambda}_\omega,\mathcal D^s},
 \qquad
 \mu^v_{(X,\omega)}
 =\mu^v_{\widehat{\Lambda}_\omega,\mathcal D^v}.
\]

\begin{proof}[Proof of Theorem~\ref{coincide theorem}]
By Proposition~\ref{density}, $\widehat{\Lambda}_\omega$
has uniform planar density $c(\omega)$.
By Proposition~\ref{Fs} and Corollary~\ref{s identity},
the limiting slope gap counts exist and the slope kernel
is direction-independent.
Thus, by Theorem~\ref{thm:general-coincidence},
we have
\[
    \mu^s_{(X,\omega)}([t,\infty))
    =\mu^v_{(X,\omega)}([t,\infty))
    =\frac{2}{c(\omega)}
    K_\omega\!\left(\frac{2t}{c(\omega)}\right)
\]
for every $t\ge0$.
The result follows from \eqref{canonical survival}.
\end{proof}

The canonical distribution can also be expressed
in terms of the first return time $\mathcal R$.
By \eqref{eq:slope-kernel-return-law} and
\eqref{canonical survival}, we have
\begin{equation}\label{sp:normalization}
    \mu^s_{(X,\omega)}=\mu^v_{(X,\omega)}
    =\left(\frac{c(\omega)}2\mathcal{R}\right)_*\nu,
\end{equation}
and
\begin{equation}
    H_\omega(t)=\nu\left\{
    \mathcal{R}\ge\frac{2t}{c(\omega)}
    \right\}.
\end{equation}
Here the subscript asterisk denotes the pushforward measure.

\begin{remark}[Relation to \cite{fu2026point}]
\label{coincidence comparison}
The equality in Theorem~\ref{coincide theorem} is consistent with the relation between angular and slope gap statistics established by Fu and Sanchez~\cite{fu2026point} using point processes and Palm distributions.
For a Veech surface, if we take the Palm distribution of the slope point process and push it forward by the map taking a configuration to its first gap, then the resulting distribution is $\mathcal R_*\nu$ in our notation (see \cite[Section~5.4]{fu2026point}).
After normalization to mean gap one, this distribution becomes $(c(\omega)\mathcal R/2)_*\nu$, which is our canonical distribution by \eqref{sp:normalization}.
Our proof derives the equality between the slope and visual gap distributions from the direction-independence
of the slope kernel via
Theorem~\ref{thm:general-coincidence}.
\end{remark}

\begin{proof}[Proof of Theorem~\ref{thm:visual-invariance}]
By Lemma~\ref{lem:slope-kernel-invariance}
and \eqref{canonical survival}, we have
\[
    H_{g\omega}(t)=H_\omega(t)
\]
for every $g\in\mathrm{SL}(2,\mathbb R)$ and $t\ge0$.
The result follows from
Theorem~\ref{whole region visual gap}.
\end{proof}

\section{Supports and extremal regions}\label{property section}
\subsection{Density and support of the canonical distribution}
Fix a Veech surface $(X,\omega)$. Let $B$ be the closed unit disk centered at the origin.
Order the visible holonomy vectors
\[
 \{p_i(Q)\}_{i=1}^{N(Q)}=\widehat{\Lambda}_\omega\cap QB
\]
by arguments in $[0,2\pi)$, where $N(Q)=\#(\widehat{\Lambda}_\omega\cap QB)$.
Using the notation of
Section~\ref{sec:full-visual-law}, let $d_i(Q)$ with
$1\le i\le N(Q)$ be the cyclic visual gaps of
$\widehat{\Lambda}_\omega\cap QB$.
For genus at least two, the no-small-gaps result of \cite{athreya2012distribution} applies.
For a marked torus, the same bound follows because the absolute determinant of two nonparallel lattice vectors is at least the covolume of the period lattice, while their lengths are at most $Q$.
Hence in both cases,
\begin{equation}\label{eq:positive-lower-bound-gap}
    \liminf_{Q \to \infty}Q^2 \min_{1\le i \le N(Q)}d_i(Q)>0.
\end{equation}
Recall that the left endpoint of the support of the canonical distribution is given by
\begin{equation}\label{eq:canonical-support-endpoint}
    \inf \operatorname{supp}\mu^v_{\widehat{\Lambda}_\omega,B} = \tau_\omega.
\end{equation}
The canonical tail function $H_\omega(t)$ is given by \eqref{canonical survival}. 
By Proposition~\ref{density}, we have 
\[
    \lim_{Q\to\infty}Q^{-2}N(Q)=\pi c(\omega)>0.
\] 
Then by \eqref{eq:positive-lower-bound-gap}, there is a strictly positive lower bound such that for all sufficiently large $Q$, all the normalized visual gaps are larger than it. Hence $\tau_\omega>0$.
Finiteness follows because the canonical distribution is a probability measure.
By the definition of the left endpoint of the support,
\begin{equation}\label{std supp}
     H_\omega(t)
     \begin{cases}
        =1 & \text{if }0\le t\le\tau_\omega,\\
        <1 & \text{if }t>\tau_\omega.
     \end{cases}
\end{equation}
Set $r_*=\essinf_\nu\mathcal R$.
By \eqref{sp:normalization}, the canonical distribution is the distribution of the rescaled return time $c(\omega)\mathcal R/2$.
Hence $\tau_\omega=c(\omega)r_*/2$.
The following consequence of the KSW section geometry will determine the support of the canonical distribution.

\begin{lemma}\label{sp:density}
The canonical distribution admits a continuous density $f_\omega$ satisfying $f_\omega(t)>0$ for every $t>\tau_\omega$.
\end{lemma}
\begin{proof}
The main tool is to use the section parametrization and finite winning polygon decomposition from \cite[Sections~2.2 and~3.2]{kumanduri2024slope}.
The section $\Omega_\omega$ is the disjoint union of finitely many triangular regions
\[
 \Omega_i:=\{M_{a,b}C_i(X,\omega):(a,b)\in T_i\},
\]
where
\[
 T_i=\{0<a\le1,\ y_i^{-1}-(m_i+n_i)a<b\le y_i^{-1}-m_i a\},
\]
and $1\le i\le N$ for some finite number $N$.
Here $C_i\in\mathrm{SL}(2,\mathbb R)$ is associated with the cusp corresponding to this region and is chosen so that the shortest positive horizontal vector in $\widehat{\Lambda}_{C_i\omega}$ is $(1,0)$.
The number $y_i>0$ is the least positive height of $\widehat{\Lambda}_{C_i\omega}$.
Let $v_i=(x_i,y_i)$ be the vector of height $y_i$ with the smallest positive $x$-coordinate, and set $m_i=x_i/y_i$.
The number $n_i>0$ is determined by the cusp.
Let $A_\omega=\sum_i \mathrm{Area}(T_i)$ be the total coordinate area of the section.
By the normalization of $\nu$ in Section~\ref{sec:slope gap section}, we have
\[
 \dd\nu|_{T_i}=A_\omega^{-1}\,\dd a\,\dd b.
\]

Consider the region $\Omega_i$. On the winning polygon for the winning vector $v=(x,y)\in\widehat{\Lambda}_{C_i\omega}$, the return time function with the parametrization of $(a,b)$ is 
\[
 \mathcal{R}_v(a,b)=\frac{y}{a(ax+by)}=\frac1{a(b+a x/y)},
\]
where $0<ax+by\le1$. Thus, $\mathcal{R}\ge y_i/a\ge y_i$ on the entire region parametrized by $T_i$. 
For any $r>y_i$, 
set $a_0=y_i/r$ and $p_0=(a_0,y_i^{-1}-m_i a_0)$.
Since $a_0x_i+(y_i^{-1}-m_ia_0)y_i=1$, the vector $v_i$ is a candidate immediately below the upper edge of $T_i$ near $p_0$.
Note that if $(x,y)$ is a winning vector on $T_i$ with $x/y>m_i$, we have
\[
 a_0x+(y_i^{-1}-m_i a_0)y
 =y/y_i+a_0y(x/y-m_i)>1.
\]
From \cite{kumanduri2024slope}, there are only finitely many winning vectors on $T_i$. We can find a neighborhood of $p_0$ in $T_i$ such that $v_i$ is a candidate, but none of these $x/y>m_i$ vectors is a candidate there.
Since the return time function $\mathcal{R}_{(x,y)}$ decreases as $x/y$ increases among candidates, we have
\[
\mathcal{R}(M_{a,b}C_i\Gamma)=\mathcal{R}_{v_i}(a,b)
\] 
on this neighborhood of $p_0$.

The level curve $b=(ar)^{-1}-m_i a$ passes through $p_0$ and lies strictly inside $T_i$ for $a>a_0$, where $a$ is sufficiently close to $a_0$.
Since this level set is a hyperbola, a line segment meets it in at most two points. By \cite{kumanduri2024slope}, $T_i$ decomposes into finitely many winning polygons. Thus, the level curve meets only finitely many points in the boundaries of winning polygons. There exists an arc of the level curve with positive length lying in the interior of a winning polygon. This holds for every $r>y_i$.
By continuity, we obtain positive-area neighborhoods with return times arbitrarily close to $r$.
Hence
\begin{equation}\label{sp:return-time-threshold}
 \essinf_{\Omega_i}\mathcal{R}=y_i,\qquad r_*=\min_{1\le i\le N} y_i.
\end{equation}

On a winning polygon $P\subseteq T_i$ for the winner $(x,y)$, by changing variables as $b=(ar)^{-1}-(x/y)a$, we get the density contribution
\begin{equation}\label{eq:winning-polygon-density}
 g_P(r)=\frac{1}{A_\omega}\int_0^1
 \ind_{P}\!\left(a,\frac1{ar}-\frac{x}{y}a\right)
 \frac{\dd a}{ar^2},\qquad r>0.
\end{equation}
For any $r\in[r_1,r_2]\subseteq(0,\infty)$, if $(a,(ar)^{-1}-xa/y)\in P$, then $(x,y)$ is a winner at this point. Thus, we have
\[
ax+(\frac{1}{ar}-\frac{xa}{y})y=\frac{y}{ar}\le 1.
\]
This implies that $a\ge y/r_2$ and
\[
\frac{1}{ar^2}\ind_{P}\!\left(a,\frac1{ar}-\frac{x}{y}a\right)\le \frac{r_2}{yr_1^2}
\]
for all $r\in[r_1,r_2]$. Note that given $r\in[r_1,r_2]$, $(a,(ar)^{-1}-xa/y)$ meets $\partial P$ in at most finitely many points. Thus, for a.e. $a\in[0,1]$, the integrand of \eqref{eq:winning-polygon-density} is continuous at $r$. By the dominated convergence theorem, $g_P$ is continuous in $r> 0$. By the construction of $r_*$, there is no density contribution over any winning polygons when $0\le r <r_*$. Set $g_P(0)=0$. Then $g_P(r)$ is constantly zero on $[0,r_*)$ and therefore continuous. 

Since the canonical distribution is $(c(\omega)\mathcal{R}/2)_*\nu$ by \eqref{sp:normalization}, we have
\[
f_\omega(t)=\frac{2}{c(\omega)}\sum_P g_P(\frac{2t}{c(\omega)}),
\]
where $P$ goes through all the winning polygons on the section $\Omega_\omega$. Then $f_\omega$ is a finite sum and therefore continuous. For every $t>\tau_\omega$, we have $2t/c(\omega)>r_*$. Choosing $i$ with $y_i=r_*$, we see that there is at least one winning polygon $P$ on $T_i$ such that $g_P(2t/c(\omega))>0$. Hence $f_\omega(t)>0$ for every $t>\tau_\omega$.
\end{proof}

\begin{proof}[Proof of Proposition~\ref{sp:canonical}]
Lemma~\ref{sp:density} gives a continuous density $f_\omega$ that is strictly positive on $(\tau_\omega,\infty)$.
By the definition of $\tau_\omega$, we have $f_\omega(t)\equiv 0$ on $[0,\tau_\omega)$. Since $f_\omega$ is continuous, $f_\omega(\tau_\omega)=0$. It follows that the support of the canonical distribution is $[\tau_\omega,\infty)$.
\end{proof}
In addition, from \eqref{sp:normalization}, we obtain that
\[
 \supp(\mathcal R_*\nu)=[r_*,\infty).
\]

\subsection{Support of weighted averages of rescaled distributions}
\begin{lemma}\label{mixture support endpoint}
Let $I$ be a compact interval of positive length, and let $w,j:I\to(0,\infty)$ be continuous functions. Suppose $\int_I w(u)\,\dd u=1$.
Let $\mu_0$ be a probability measure on $[0,\infty)$ with support $S$.
Define a probability measure $\mu$ by
\[
 \mu(E)=\int_I w(u)\,
 \mu_0\bigl(\{z\in[0,\infty):z/j(u)\in E\}\bigr)\,\dd u
\]
for every Borel set $E\subseteq[0,\infty)$.
Then
\begin{equation}\label{eq:mixture-support}
 \supp\mu=\overline{\bigcup_{u\in I}j(u)^{-1}S}.
\end{equation}
Writing $J=\max_I j$ and $\tau=\inf S$, we have $\inf\supp\mu=\tau/J$.
In particular, if $S=[\tau,\infty)$, then $\supp\mu=[\tau/J,\infty)$.
\end{lemma}
\begin{proof}
    Given an open set $V$, if $V\cap \overline{\bigcup_{u\in I}j(u)^{-1}S}=\emptyset$, we have $\mu_0(\{z:z/j(u)\in V\})=0$ for all $u\in I$. Thus, $\mu(V)=0$. This implies $\supp\mu\subseteq\overline{\bigcup_{u\in I}j(u)^{-1}S}$.

    Conversely, fix $u_0\in I$, $z_0\in S$, and an open neighborhood $V$ of $z_0/j(u_0)$. Since the map $(u,z)\mapsto z/j(u)$ is continuous, there exist a relatively open interval $u_0\in U\subseteq I$ and an open neighborhood $z_0\in W$ such that for all $u \in U$ and $z\in W$, we have $z/j(u)\in V$. Hence
    \[
    W\subseteq\{z\in[0,\infty):z/j(u)\in V\}
    \] 
    for all $u \in U$. Since $z_0\in S$, we have $\mu_0(W)>0$. The positivity and continuity of $w$ imply $\int_Uw(u)\dd u>0$. Thus
    \[
     \mu(V)\ge\mu_0(W)\int_Uw(u)\dd u>0.
    \]
    This implies that $\bigcup_{u\in I}j(u)^{-1}S\subseteq\supp\mu$. Since $\supp\mu$ is a closed set, we can take closures on both sides and get the converse direction.

    Taking the infima on both sides of \eqref{eq:mixture-support} gives $\inf \supp\mu=\tau/J$. Moreover, if $S=[\tau,\infty)$, we obtain $\supp\mu=[\tau/J,\infty)$.
\end{proof}

\subsection{Extremality of the disk}
\begin{proof}[Proof of Theorem~\ref{whole region endpoint}]
Theorem~\ref{whole region visual gap} gives
\[
    \mu^v_{\widehat{\Lambda}_\omega,\mathcal{D}}([t,\infty))
    =\frac{1}{2\pi}\int_0^{2\pi}
    \rho_{\mathcal{D}}(\phi)
    H_\omega(\rho_{\mathcal{D}}(\phi)t)
    \,\dd\phi,
\]
where
\[
    \rho_\mathcal{D}(\phi)=\frac{\pi r_\mathcal{D}(\phi)^2}{\mathrm{Area}(\mathcal{D})}
\]
with $\phi\in[0,2\pi]$.
We apply Lemma~\ref{mixture support endpoint}
with $I=[0,2\pi]$ and
\[
    w(\phi)=\frac{\rho_{\mathcal D}(\phi)}{2\pi},
\]
\[
    j(\phi)=\rho_{\mathcal D}(\phi).
\]
By Proposition~\ref{sp:canonical}, we obtain
\[
    \supp\mu^v_{\widehat{\Lambda}_\omega,\mathcal D}
    =\left[
    \frac{\tau_\omega}{\max_\phi\rho_{\mathcal D}(\phi)},
    \infty\right).
\]
Since
\[
    \max_\phi\rho_{\mathcal D}(\phi)
    =\frac{\pi R_{\mathcal D}^2}
    {\mathrm{Area}(\mathcal D)},
\]
we obtain \eqref{sp:full-v}.
Moreover,
\[
 \frac{\mathrm{Area}(\mathcal{D})}{R_{\mathcal{D}}^2}
 =\frac12\int_0^{2\pi}\frac{r_{\mathcal{D}}(\phi)^2}{R_{\mathcal{D}}^2}\,\dd\phi
 \le\pi.
\]
Equality holds if and only if $r_{\mathcal{D}}(\phi)\equiv R_{\mathcal{D}}$, by continuity, which is equivalent to $\mathcal{D}$ being a disk centered at the origin.
This proves the extremal statement.
\end{proof}

\begin{proof}[Proof of Proposition~\ref{changing observation region}]
The ellipse $gB$ has area $\pi$ and maximum radius $\lambda$, while $B$ has area $\pi$ and maximum radius $1$. Therefore by Theorem~\ref{whole region endpoint}, we have
\[
 \supp\mu^v_{\widehat{\Lambda}_\omega,B}=[\tau_\omega,\infty),
 \qquad
 \supp\mu^v_{\widehat{\Lambda}_\omega,gB}
 =[\tau_\omega/\lambda^2,\infty).
\]
These supports differ because $\tau_\omega>0$ and $\lambda>1$. This implies that $\mu^v_{\widehat{\Lambda}_\omega,B}\ne\mu^v_{\widehat{\Lambda}_\omega,gB}$.
Applying Theorem~\ref{thm:visual-invariance} with the fixed region $gB$ gives $\mu^v_{\widehat{\Lambda}_{g\omega},gB}=\mu^v_{\widehat{\Lambda}_\omega,gB}$. Hence we obtain the proposition.
\end{proof}

\subsection{Extremality of the triangle and the circular sector}
\begin{proposition}\label{sp:regions}
    Let $(X,\omega)$ be a Veech surface, let $\mathcal{D}$ be a local star-shaped region, and let $\tau_\omega$ be the left endpoint of the support of the canonical distribution.
    \begin{enumerate}[label=(\arabic*)]
        \item Let $X_{\mathcal{D}}=\underset{0\le \beta \le 1}{\max}x_{\mathcal{D}}(\beta)$.
        Then we have
        \begin{equation}\label{sp:local-s}
            \supp\mu^s_{\widehat{\Lambda}_\omega,\mathcal{D}}
            =\left[\frac{2\mathrm{Area}(\mathcal{D})\tau_\omega}{X_{\mathcal{D}}^2},\infty\right).
        \end{equation}
        Moreover, the left endpoint of the support attains the maximum $\tau_\omega$ if and only if the region is a dilation of $\mathcal{D}^s$.

        \item Let $R_{\mathcal{D}}=\underset{0\le \phi \le \frac{\pi}{4}}{\max}r_{\mathcal{D}}(\phi)$.
        Then we have
        \begin{equation}\label{sp:local-v}
            \supp\mu^v_{\widehat{\Lambda}_\omega,\mathcal{D}}
            =\left[\frac{8\mathrm{Area}(\mathcal{D})\tau_\omega}{\pi R_{\mathcal{D}}^2},\infty\right).
        \end{equation}
        Moreover, the left endpoint of the support attains the maximum $\tau_\omega$ if and only if the region is a dilation of $\mathcal{D}^v$.
    \end{enumerate}
\end{proposition}
\begin{proof}
By Theorem~\ref{general gap formula} and~\eqref{canonical survival},
\[
 \mu^s_{\widehat{\Lambda}_\omega,\mathcal{D}}([t,\infty))
 =\frac1{2\mathrm{Area}(\mathcal{D})}\int_0^1x_{\mathcal{D}}(\beta)^2
       H_\omega\!\left(\frac{x_{\mathcal{D}}(\beta)^2}{2\mathrm{Area}(\mathcal{D})}t\right)\,\dd\beta.
\]
The weights integrate to one because
\[
 2\mathrm{Area}(\mathcal{D})=\int_0^1x_{\mathcal{D}}(\beta)^2\,\dd\beta.
\]
Proposition~\ref{sp:canonical} and Lemma~\ref{mixture support endpoint} give the first support formula.
Observe that
\[
    \underset{0 \le \beta \le 1}{\min}\frac{\mathrm{Area}(\mathcal{D})}{x_{\mathcal{D}}(\beta)^2}
    =\dfrac{\mathrm{Area}(\mathcal{D})}{X_{\mathcal{D}}^2}
    =\dfrac{1}{2}\int_0^{1}\frac{x_{\mathcal{D}}(\beta)^2}{X_{\mathcal{D}}^2}\dd \beta
    \le \frac{1}{2}.
\]
Equality holds if and only if $x_{\mathcal{D}}(\beta)\equiv X_{\mathcal{D}}$, by continuity.
This is equivalent to $\mathcal{D}$ being a dilation of $\mathcal{D}^s$, and proves the first extremal statement.

For angles, the same formulae give
\[
 \mu^v_{\widehat{\Lambda}_\omega,\mathcal{D}}([t,\infty))
 =\frac1{2\mathrm{Area}(\mathcal{D})}\int_0^{\pi/4}r_{\mathcal{D}}(\phi)^2
       H_\omega\!\left(\frac{\pi r_{\mathcal{D}}(\phi)^2}{8\mathrm{Area}(\mathcal{D})}t\right)\,\dd\phi.
\]
Here $2\mathrm{Area}(\mathcal{D})=\int_0^{\pi/4}r_{\mathcal{D}}(\phi)^2\,\dd\phi$.
Applying Proposition~\ref{sp:canonical} and Lemma~\ref{mixture support endpoint} gives the second support formula.
Observe that
\[
    \underset{0 \le \phi \le \frac{\pi}{4}}{\min}\frac{\mathrm{Area}(\mathcal{D})}{r_{\mathcal{D}}(\phi)^2}
    =\dfrac{\mathrm{Area}(\mathcal{D})}{R_{\mathcal{D}}^2}
    =\dfrac{1}{2}\int_0^{\frac{\pi}{4}}\frac{r_{\mathcal{D}}(\phi)^2}{R_{\mathcal{D}}^2}\dd \phi
    \le \frac{\pi}{8}.
\]
Equality holds if and only if $r_{\mathcal{D}}(\phi)\equiv R_{\mathcal{D}}$, by continuity, which is equivalent to $\mathcal{D}$ being a dilation of $\mathcal{D}^v$.
This proves the second extremal statement.
\end{proof}

Thus $\mathcal{D}^s$ and $\mathcal{D}^v$ maximize the left endpoints of the supports for slopes and angles, respectively, and Theorem~\ref{coincide theorem} identifies their distributions.
For other regions, changing the radial boundary generally changes both the distribution and the left endpoint of its support.

\section*{Acknowledgements}
I am grateful to my advisor, Yitwah Cheung, for his patient guidance and valuable suggestions, which helped me recognize subtle points I had overlooked and clarify the central questions of this work.
I also thank Albert Artiles for many detailed and helpful discussions, for recommending important references, and for explaining foundational techniques.

\section*{Declaration of AI use}
The main mathematical ideas and overall proof strategy
are my own.
I used ChatGPT to assist with the literature review,
explore generalizations, develop and refine some of
the mathematical arguments, and revise parts of
the exposition.
I independently checked all AI-assisted arguments incorporated into the paper and verified the accuracy and relevance of the references suggested by the tool and retained in the manuscript.
I take full responsibility for the mathematical content, references, and final text.

\newpage
\bibliographystyle{plain}
\bibliography{references}

\end{document}